\documentclass[pdflatex,referee,sn-mathphys-num]{sn-jnl}

\usepackage{graphicx}%
\usepackage{tikz}%
\usetikzlibrary{arrows.meta}%
\usepackage{multirow}%
\usepackage{amsmath,amssymb,amsfonts}%
\usepackage{amsthm}%
\usepackage{mathrsfs}%
\usepackage[title]{appendix}%
\usepackage{xcolor}%
\usepackage{textcomp}%
\usepackage{manyfoot}%
\usepackage{booktabs}%
\usepackage{algorithm}%
\usepackage{algorithmicx}%
\usepackage{algpseudocode}%
\usepackage{listings}%

\usepackage{dsfont}

\usepackage{xcolor}

\newif\ifmarkgptthree
\markgptthreefalse
\definecolor{odmdGPTThreeBlue}{HTML}{0057B8}
\newcommand{\gptthreecolor}{\ifmarkgptthree\color{odmdGPTThreeBlue}%
  \hypersetup{linkcolor=odmdGPTThreeBlue,citecolor=odmdGPTThreeBlue,urlcolor=odmdGPTThreeBlue}\fi}
\DeclareRobustCommand{\gptthree}[1]{{\gptthreecolor #1}}
\newenvironment{odmdgptthree}{\gptthreecolor}{}
\newcommand{\frankrevisioncolor}{\color{red}%
  \hypersetup{linkcolor=red,citecolor=red,urlcolor=red}}

\theoremstyle{thmstyleone}%
\newtheorem{theorem}{Theorem}
\newtheorem{lemma}[theorem]{Lemma}

\theoremstyle{thmstyletwo}%
\newtheorem{example}{Example}%
\newtheorem{remark}{Remark}%

\theoremstyle{thmstylethree}%

\providecommand{\doiurl}[1]{}
\renewcommand{\doiurl}[1]{}

\newenvironment{odmdrevision}{}{}
\begin{document}

\title[Observable Dynamic Mode Decomposition for Goal-Oriented Model Reduction]{Observable Dynamic Mode Decomposition for Goal-Oriented Model Reduction}


\author[1]{\fnm{Zhicheng} \sur{Zhang}}\email{2111163@tongji.edu.cn}

\author*[2]{\fnm{Hao} \sur{Wu}}\email{hwu81@sjtu.edu.cn}

\author*[3,4,5]{\fnm{Frank} \sur{No\'e}}\email{frank.noe@fu-berlin.de}

\affil[1]{School of Mathematical Sciences, Tongji University, Shanghai, China}

\affil[2]{School of Mathematical Sciences, Institute of Natural Sciences and MOE-LSC, Shanghai Jiao Tong University, Shanghai, China}

\affil[3]{Department of Mathematics and Computer Science and Department of Physics, Freie Universität Berlin, Berlin, Germany}

\affil[4]{Department of Chemistry, Rice University, Houston, Texas 77005, USA}

\affil[5]{Microsoft Research AI4Science, Berlin, Germany}


\abstract{
Modeling and model reduction of stochastic dynamics commonly aim to
preserve the dominant dynamical processes of a system. However, these
processes are not necessarily those most relevant to a particular observable. In this work, we develop an operator-theoretic
framework for identifying low-dimensional representations that are
both dynamically closed and informative for predicting future values of the observable.
We introduce an observable-augmented Koopman operator and define observable-oriented
invariant subspaces based on this operator. Building on this framework, we develop a sufficient condition for both dynamical closure and observable predictability, and derive corresponding error bounds under approximate invariance. Based on these theoretical results, we develop a
data-driven method for observable-oriented model reduction, termed
observable dynamic mode decomposition (ODMD). Using given dictionary functions, the method constructs finite-dimensional estimates of the observable-augmented Koopman operators and then identifies approximately observable-oriented invariant subspaces. Numerical experiments on a finite-state Markov model and continuous-state diffusion processes demonstrate that ODMD effectively identifies the dynamical processes most relevant to the observable while suppressing observable-irrelevant dynamics of the full system.
}




\maketitle

\section{Introduction}

Constructing reduced models that capture essential dynamical behavior is a recurring problem in many areas of science and engineering. For stochastic dynamical systems, identifying dominant dynamical processes provides a useful basis for constructing simplified
descriptions of the system's evolution. This perspective has motivated a variety of data-driven approaches, including Markov state models (MSMs), dynamic mode decomposition (DMD), extended dynamic mode decomposition (EDMD), time-lagged independent component analysis (TICA), and variational methods for conformational dynamics (VAC)
\cite{Prinz_JCP_2011,PerezHernandez_JCP_2013,Noe_Nueske_MMS_2013,
Nueske_JCTC_2014,Wu_Noé_JNS_2020, Schmid_JFM_2010_DMD, Williams_JNS_2015_EDMD}. 
Many of these methods can be understood within a common operator-theoretic framework based on the Koopman and Perron--Frobenius operators \cite{Klus_JNS_2018_Review}. These operators describe the evolution of observables and probability densities, respectively, through linear transformations on suitable function spaces, even when the underlying dynamics
are nonlinear and stochastic. Their dominant eigenfunctions or singular functions characterize slowly relaxing or slowly decorrelating processes and therefore provide a natural basis for kinetic model reduction. 

Within this framework, VAC provides a criterion for approximating slow relaxation modes of reversible dynamics, while the variational approach for Markov processes (VAMP) does not require reversibility or stationarity \cite{Wu_Noé_JNS_2020}. Building on VAMP, VAMPnets use neural networks to learn nonlinear feature representations and kinetic models directly from
trajectory data \cite{Mardt_NatCommun_2018_VAMPnets, chen2019nonlinear, liu2023graphvampnets}. These methods and related operator-theoretic methods have been widely applied to the analysis and modeling of dynamical systems, including those arising in fluid mechanics \cite{Rowley_JFM_2009_spectral, Taira_AIAA_2017_Overview} and molecular dynamics
\cite{Noe_Clementi_COSB_2017,Husic_Pande_arxiv_2017,Noe_JCP_2019}.

However, the dominant slow processes are not necessarily those relevant to a particular scientific question. A system may contain very slow degrees of freedom that have little influence on the physical quantity under investigation, while the relevant information may be encoded in faster processes. The following example illustrates this point.

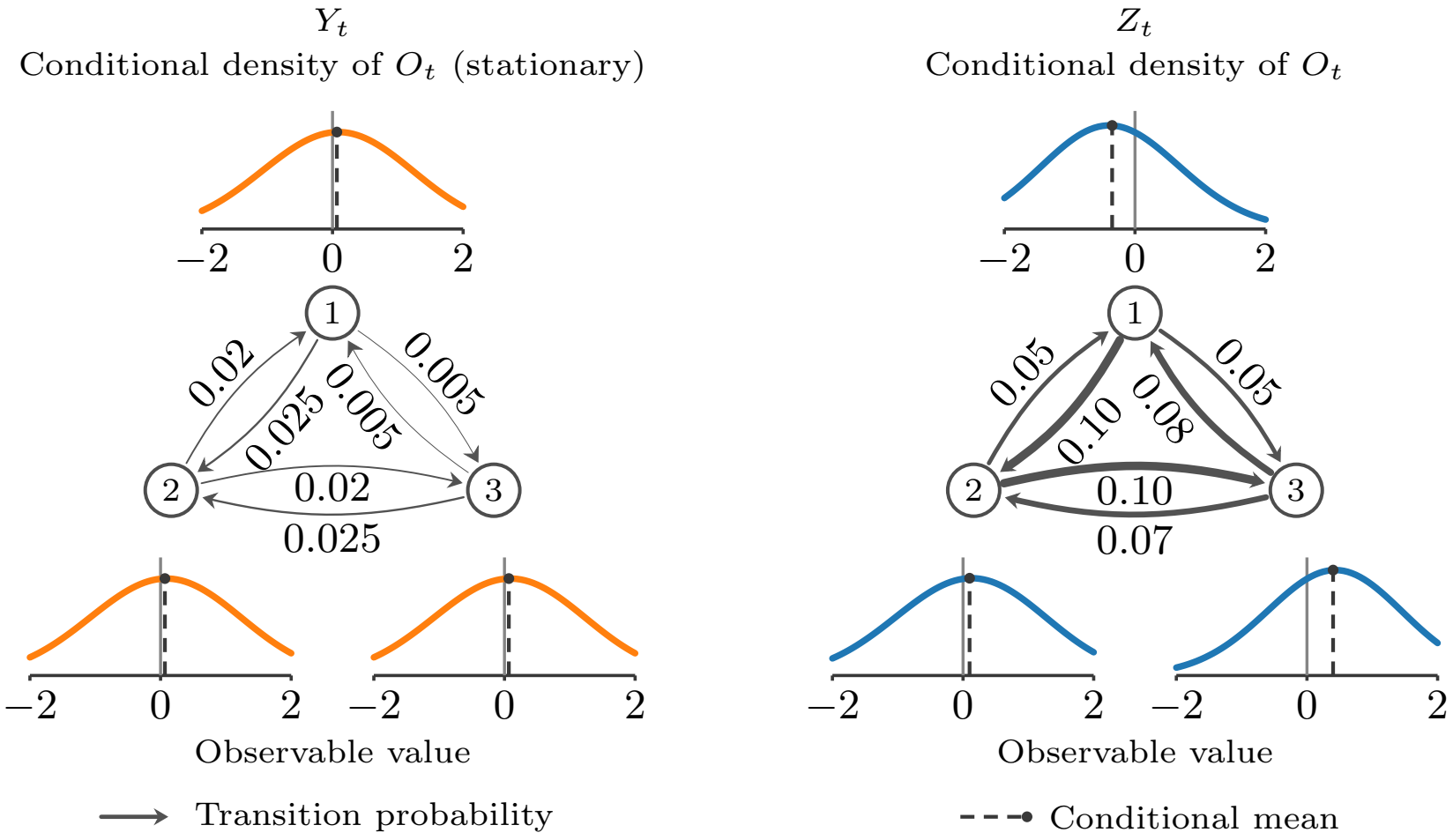
\begin{figure}[!htbp]
    \centering
    \begingroup
    \definecolor{ODMDConditionZ}{HTML}{1F77B4}
    \definecolor{ODMDConditionY}{HTML}{FF7F0E}

    \tikzset{odmdTransition/.style={
      draw=black!68, line cap=round, line width={18pt*(#1)},
      -{Stealth[length=3.1pt,width=3.6pt]}, shorten >=0.9pt, shorten <=0.7pt
    }}

    \newcommand{\ODMDTriangle}[7]{%
      \draw[odmdTransition={#2}] (#1-1) to[bend left=13]
        node[odmdProbabilityLabel,pos=0.49,below=1.2pt] {\gptthree{$#2$}} (#1-2);
      \draw[odmdTransition={#3}] (#1-2) to[bend left=13]
        node[odmdProbabilityLabel,above=1.2pt] {$#3$} (#1-1);
      \draw[odmdTransition={#4}] (#1-2) to[bend left=13]
        node[odmdProbabilityLabel,below=0.55pt] {$#4$} (#1-3);
      \draw[odmdTransition={#5}] (#1-3) to[bend left=13]
        node[odmdProbabilityLabel,below=1.2pt] {$#5$} (#1-2);
      \draw[odmdTransition={#6}] (#1-1) to[bend left=13]
        node[odmdProbabilityLabel,above=1.2pt] {$#6$} (#1-3);
      \draw[odmdTransition={#7}] (#1-3) to[bend left=13]
        node[odmdProbabilityLabel,pos=0.66,below=1.2pt] {\gptthree{$#7$}} (#1-1);
    }

    \newcommand{\ODMDDensity}[4]{%
      \begin{scope}[shift={(#1,#2)},x=0.49cm,y=2.06cm]
        \draw[odmdAxis] (-2,0) -- (2,0);
        \draw[odmdDensityAxis] (0,0) -- (0,0.43);
        \draw[draw=#3,line width=1.4pt,line cap=round]
          plot[variable=\obs,domain=-2:2,samples=65] (\obs,{odmdMix(\obs,#4)});
        \pgfmathsetmacro{\odmdMean}{0.5-(#4)}
        \pgfmathsetmacro{\odmdDensityAtMean}{odmdMix(\odmdMean,#4)}
        \draw[odmdMeanMark] (\odmdMean,0) -- (\odmdMean,\odmdDensityAtMean);
        \fill[black!78] (\odmdMean,\odmdDensityAtMean) circle[radius=1.15pt];
        \foreach \obs in {-2,0,2} {
          \draw[odmdAxis] (\obs,0) -- ++(0,-0.019);
          \node[anchor=north,inner sep=2pt,font=\scriptsize] at (\obs,-0.019) {$\obs$};
        }
      \end{scope}%
    }

    \begin{tikzpicture}[
      font=\footnotesize,
      odmdNode/.style={circle,draw=black!70,line width=0.75pt,
        minimum size=0.39cm,inner sep=0pt,fill=white},
      odmdAxis/.style={draw=black!78,line width=0.68pt},
      odmdDensityAxis/.style={draw=black!48,line width=0.64pt},
      odmdProbabilityLabel/.style={midway,sloped,font=\scriptsize,inner sep=0.8pt},
      odmdMeanMark/.style={draw=black!78,line width=0.80pt,densely dashed},
      declare function={
        odmdNormal(\obs,\mu)=exp(-0.5*(\obs-\mu)^2)/sqrt(2*pi);
        odmdMix(\obs,\w)=\w*odmdNormal(\obs,-0.5)+(1-\w)*odmdNormal(\obs,0.5);
      }
    ]
      \pgfmathsetmacro{\odmdMarginalWeight}{893/2060}

      \node at (2.54,5.00) {$Y_t$};
      \node at (2.54,4.67) {Conditional density of $O_t$ (stationary)};
      \node[odmdNode] (Y-1) at (2.54,2.82) {$1$};
      \node[odmdNode] (Y-2) at (1.33,1.49) {$2$};
      \node[odmdNode] (Y-3) at (3.75,1.49) {$3$};
      \ODMDTriangle{Y}{0.025}{0.02}{0.02}{0.025}{0.005}{0.005}
      \ODMDDensity{2.54}{3.45}{ODMDConditionY}{\odmdMarginalWeight}
      \ODMDDensity{1.25}{0.10}{ODMDConditionY}{\odmdMarginalWeight}
      \ODMDDensity{3.83}{0.10}{ODMDConditionY}{\odmdMarginalWeight}
      \node at (2.54,-0.47) {Observable value};

      \begin{scope}[xshift=6.02cm]
        \node at (2.54,5.00) {$Z_t$};
        \node at (2.54,4.67) {Conditional density of $O_t$};
        \node[odmdNode] (Z-1) at (2.54,2.82) {$1$};
        \node[odmdNode] (Z-2) at (1.33,1.49) {$2$};
        \node[odmdNode] (Z-3) at (3.75,1.49) {$3$};
        \ODMDTriangle{Z}{0.10}{0.05}{0.10}{0.07}{0.05}{0.08}
        \ODMDDensity{2.54}{3.45}{ODMDConditionZ}{0.85}
        \ODMDDensity{1.25}{0.10}{ODMDConditionZ}{0.40}
        \ODMDDensity{3.83}{0.10}{ODMDConditionZ}{0.10}
        \node at (2.54,-0.47) {Observable value};
      \end{scope}

      \draw[odmdTransition={0.05}] (0.78,-0.96) -- (1.34,-0.96);
      \node[anchor=west] at (1.38,-0.96) {Transition probability};
      \draw[odmdMeanMark] (7.25,-0.96) -- (7.75,-0.96);
      \fill[black!78] (7.75,-0.96) circle[radius=1.15pt];
      \node[anchor=west] at (7.79,-0.96) {Conditional mean};
      \pgfresetboundingbox
      \path[use as bounding box] (-0.25,-1.29) rectangle (11.03,5.24);
    \end{tikzpicture}
    \endgroup
     \caption{Transition dynamics of the state variables and conditional densities of the observable in the nine-state
    Markov chain of Example~\ref{exa:guiding-nine-state}.
    The arrows indicate transitions between distinct states of $Y_t$ and
    $Z_t$, with their widths proportional to the corresponding
    directional transition probabilities.
    The curves next to the nodes represent the conditional densities
    of $O_t$ given the corresponding states, with dashed lines marking
    their means.
    The three conditional densities given the states of $Y_t$ coincide
    at stationarity, whereas those given the states of $Z_t$ vary
    across states.}
    \label{fig:guiding-nine-state}
\end{figure}

\begin{odmdrevision}
\begin{example}\label{exa:guiding-nine-state}
Consider a nine-state Markov chain $X_t=(Y_t,Z_t)$, where $Y_t$ and
$Z_t$ are independent Markov chains on $\{1,2,3\}$.
\gptthree{The off-diagonal transition probabilities are smaller for
$Y_t$ than for $Z_t$ (see Fig.~\ref{fig:guiding-nine-state}), consistent
with the separation of implied timescales in Section~\ref{sec:HMM}.}
The conditional distribution of the
observable $O_t$ given $X_t$ depends only on $Z_t$, and a reduced representation for predicting future values of $O_t$
can therefore be constructed from functions of $Z_t$ alone.
Yet the leading VAMP coordinates in this example primarily capture
the slower dynamics of $Y_t$ and thus retain little information
for predicting $O_t$. This example will be examined in detail in
Section~\ref{sec:HMM}.
\end{example}
\end{odmdrevision}

In molecular kinetics, Husic and Noé \cite{Husic_Noe_JCP_2019}
showed that the slowest modes identified by conventional variational
methods may fail to capture the processes of scientific interest. They proposed a deflation-based extension of VAMP to obtain more interpretable nondominant reaction coordinates and demonstrated how removing the contributions of selected slow modes from the input features can redirect subsequent kinetic modeling toward other processes. However, selectively excluding undesired modes requires their identification and selection, typically based on physical interpretation. Moreover, subsequent kinetic models are still constructed using conventional kinetic variational criteria on the deflated features, without directly optimizing the prediction of a prescribed observable. 
An alternative approach is to model the generally non-Markovian
dynamics of the observable directly, using methods such as hidden Markov
models \cite{Noe_Wu_JCP_2013}, observable operator models \cite{Wu_Prinz_Noe_JCP_2015,Wu_Noe_NIPS_2016}, or memory-kernel
models \cite{Dominic_Huang_PNAS_2023}. But these approaches do not directly establish a
connection between the dynamical modes underlying the evolution of the observable
and the original system states. This limits their ability to
identify and interpret the state-space structures responsible
for the dynamics of the observable.

The idea that model reduction should depend on the prediction task rather than solely on the full-state dynamics also appears in the modeling of different classes of dynamical systems. For stable linear input-output systems, balanced truncation retains state directions that are both readily excited by the inputs and strongly reflected in the outputs, using controllability and observability Gramians to assess their importance \cite{Moore_IEEE_TAC_1981, Dullerud_Paganini_2000}. Empirical extensions use simulation or experimental data to identify input-output-relevant directions in nonlinear systems \cite{Lall_Marsden_Glavaski_2002}. Goal-oriented projection methods incorporate prescribed outputs into the construction of reduced spaces. For example, Bui-Thanh et al. optimize the projection basis by minimizing output errors subject to the reduced governing equations \cite{BuiThanh_JCP_2007}, while Borggaard et al. augment a global POD basis with local goal-oriented basis functions \cite{Borggaard_CAMWA_2016}.
Although these approaches share the objective of preserving task-relevant dynamical information, they are primarily developed for deterministic systems and typically require either knowledge of the governing equations or the ability to perform controlled perturbation experiments, limiting their applicability to complex stochastic dynamical systems.
Beyond traditional model reduction methods, recent studies have explored data-driven approaches to constructing closed macroscopic dynamics for prescribed observables. Chen et al.\ \cite{Chen_NatComputSci_2024} proposed jointly learning additional closure coordinates and their stochastic dynamics under a generalized stochastic Onsager principle. Chen and Li \cite{Chen_partial_obs_nips2024} developed an approach to learning macroscopic dynamics using autoencoders and partial microscopic force evaluations, exploiting the sparsity of microscopic interactions to reduce computational costs. More recently, Han et al.\ \cite{Han_without_Reconstructing_2026} proposed a reconstruction-free approach to learning latent representations and transition dynamics for macroscopic prediction, using an alternating training strategy to avoid degeneracies in joint optimization. These studies demonstrate the potential of learning additional latent variables to construct closed and predictive macroscopic models. 
\gptthree{We consider a Markov process and a prescribed observable
whose conditional distribution depends on the current state. Our goal
is to learn a low-dimensional state representation that is dynamically
closed and preserves the information needed to predict the observable
at multiple future times.} To formulate this problem, we
introduce an observable-augmented Koopman operator that characterizes the joint
future evolution of the system state and the observable. Based on this
operator, we define observable-oriented invariant subspaces and establish
their fundamental properties. In particular, it can be shown that invariance
provides a unified mathematical condition for dynamic closure and observable
predictability. We further introduce approximate observable-oriented
invariance and derive quantitative error bounds for both properties.
These results provide a theoretical foundation for observable-oriented model reduction of stochastic dynamics, in which dynamical relevance is assessed with respect to a prescribed observable rather than solely by the dominant timescales of the full system.

To obtain a practical method from trajectory data, we develop a
finite-dimensional approximation of the observable-augmented Koopman operator
using dictionary functions of the state and the observable. We formulate the
identification of approximately observable-oriented invariant subspaces as a
finite-dimensional optimization problem and develop a first-order
Riemannian optimization method for solving it. This leads to a
data-driven model reduction method that we call observable dynamic mode decomposition (ODMD). Rather than focusing exclusively on the dominant dynamics of the full system, ODMD identifies dynamical variables that retain the information required for predicting the future observable. In our numerical examples, ODMD successfully identifies the
observable-relevant dynamics despite their shorter timescales.

The remainder of this paper is organized as follows.
Section~\ref{sec:preliminaries} introduces the problem setting and
reviews the Koopman operator framework for Markov processes.
Section~\ref{sec:theory} introduces the observable-augmented Koopman operator
and develops the theory of observable-oriented invariant subspaces.
Section~\ref{sec:data-driven} presents the data-driven approximation
of the observable-augmented Koopman operator and develops the ODMD method.
Section~\ref{sec:numerical} illustrates the proposed method using a
finite-state Markov chain, a continuous diffusion process under the original and nonlinearly mixed observations. Finally, Section~\ref{sec:conclusion} concludes the paper.

\bmhead{Notation}
For the reader's convenience, we collect the main notation used throughout the paper. $\mathcal L^2(\mathbb A,\rho)=\{f|\left\langle  f, f \right\rangle _\rho<\infty,f:\mathbb A\mapsto\mathbb R\}$ denotes the Hilbert space deduced from the weighted inner product $\left\langle f,g\right\rangle_\rho=\int_{\mathbb A}f(x)g(x)\rho(x)\mathrm dx$ for a probability density function $\rho$ defined in $\mathbb A$, and $\Vert f\Vert_\rho=\sqrt{\left\langle f,f\right\rangle_\rho}$ represents the weighted $\mathcal L^2$ norm for $f\in\mathcal L^2(\mathbb A,\rho)$. For a set $\mathbb A$, $\mathbb A^k$ with $k\geq 1$ represents the $k$-fold Cartesian product of $\mathbb A$. For probability densities $\rho,\rho^\prime$, we define $(\rho\otimes\rho')(x,x')=\rho(x)\rho'(x')$ and $\rho^{\otimes k}(x_1,\ldots,x_k)=\prod_{i=1}^k\rho(x_i)$. $\|\cdot\|$ denotes the Euclidean norm of a vector, the spectral norm of a matrix, or the operator norm of an operator, depending on the context.
$\|\cdot\|_{\mathrm{Frob}}$ and $\|\cdot\|_{\mathrm{HS}}$ denote the Frobenius norm of a matrix and the Hilbert--Schmidt (HS) norm of an operator, respectively.
$I$ represents an identity matrix of appropriate dimension, while $\mathbf 0$ represents a zero column vector of appropriate dimension.
\gptthree{We write \(e_1=(1,0,\ldots,0)^\top\) for the first coordinate vector, with dimension determined by the context.
For a condition $C$, $\mathbf{1}_{\{C\}}$ is its indicator,
equal to $1$ when $C$ holds and $0$ otherwise.}
$\mathcal N(\mu,\sigma^2)$ represents a Gaussian distribution with
mean $\mu$ and variance $\sigma^2$.

\section{Preliminaries}\label{sec:preliminaries}

\subsection{Problem setting}\label{sec:problem-setting}

Let $\{X_t\}_{t\ge0}$ be a Markov process on a state space $\mathbb X$.
Associated with the state process is a prescribed observable process $\{O_t\}_{t\ge0}$ taking values in an observable space $\mathbb O$.
We assume that, for each time $t$, the conditional distribution of
$O_t$ depends only on the instantaneous state $X_t$.
Specifically, given the entire
history of the state and observable processes
$\{(X_s,O_s)\}_{0\le s\le t}$, conditional distributions of $O_{t'},X_{t'}$ with $t'>t$ satisfy
\begin{eqnarray*}
\mathbb{P}(O_{t'}\in\mathbb{A},X_{t'}\in\mathbb{B}\mid\{(O_{s},X_{s})\}_{0\le s\le t}) & = & \mathbb{P}(O_{t'}\in\mathbb{A},X_{t'}\in\mathbb{B}\mid X_{t})\\
\mathbb{P}(O_{t'}\in\mathbb{A}\mid X_{t'},\{(O_{s},X_{s})\}_{0\le s\le t}) & = & \mathbb{P}(O_{t'}\in\mathbb{A}\mid X_{t'})
\end{eqnarray*}
for any measurable $\mathbb A\subseteq \mathbb O$ and $\mathbb B\subseteq \mathbb X$, and both conditional distributions are assumed to be time-homogeneous.

In many applications, the state $X_t$ represents the complete microscopic
configuration of a complex dynamical system, whereas the observable $O_t$
corresponds to experimentally measurable quantities or macroscopic
functional observables. Although the full dynamics of $X_t$ determines
the evolution of the observable, not all microscopic degrees of freedom are
equally relevant to the prediction of the observable. Consequently, a latent
representation designed specifically for the observable may require
substantially fewer variables than a representation intended to capture
the complete system dynamics. This motivates the search for an
observable-oriented encoding that preserves only the dynamical information
necessary for predicting the future behavior of the observable.

In this paper, we aim to identify a latent variable
$\xi(X_t)\in\mathbb R^m$ such that the following two properties are
approximately satisfied for a given lag time $\tau>0$:
\begin{description}

\item[{Dynamic closure}]
The representation $\xi$ has linear conditional-mean closure
at lag time $\tau$ if there exists a matrix $G\in\mathbb R^{m\times m}$ such that
\begin{equation}\label{eq:init-closure}
\mathbb E[
\xi(X_{t+\tau})\mid X_t=x
]
=
G^\top\xi(x).
\end{equation}
In other words, the conditional means of the selected state observables can be propagated linearly using the current representation $\xi(X_t)$, without requiring access to the full microscopic state $X_t$. This condition implies that $\operatorname{span}\{\xi_1,\ldots,\xi_m\}$
is invariant under the Koopman operator of the process
$\{X_t\}_{t\geq 0}$ at lag time $\tau$
(see Section~\ref{sec:Koopman}).

\item[{Predictability of the observable}]
The latent variable $\xi(X_t)$ preserves the information required to
predict statistical properties of the future observable. More specifically, for any function
$h:\mathbb O^k\to\mathbb R$ satisfying a mild integrability condition, there exists a vector $b$ such that
\[
\mathbb E\left[
h(O_{t+\tau},\ldots,O_{t+k\tau})
\mid X_t=x
\right]
=
b^\top\xi(x).
\]

\end{description}

\begin{remark}
The notion of dynamic closure considered in this paper concerns
the linear propagation of conditional means and does not, by itself,
imply that the reduced process is Markovian. Nevertheless, the learned
representation may provide a low-dimensional description of an
underlying observable-relevant Markov subprocess, as illustrated by the
numerical examples in Section~\ref{sec:numerical}.
\end{remark}

\subsection{Koopman operator}\label{sec:Koopman}

A fundamental tool for analyzing the dynamics of a Markov process is the
Koopman operator \cite{koopman1931hamiltonian}. For a lag time $\tau>0$, the Koopman operator
$\mathcal{K}^{\tau}$ is
defined by
\[
\mathcal{K}^{\tau}f(x)
=
\mathbb{E}\!\left[f(X_{t+\tau})\,\middle|\,X_t=x\right],
\]
for any state observable $f:\mathbb X\mapsto\mathbb R$.
Despite the generally nonlinear dynamics of $\{X_t\}$, the Koopman
operator is linear and therefore admits a spectral characterization of
the dynamics. Its leading eigenfunctions for reversible systems, or its leading singular functions in the general setting,
capture the dominant dynamical components of the underlying process \cite{Noe_Nueske_MMS_2013, Nueske_JCTC_2014, Wu_Noé_JNS_2020}.
However, the classical Koopman operator is constructed solely from the
state process $\{X_t\}$ and therefore characterizes the complete system
dynamics. As a result, its dominant spectral components are not
necessarily the most informative for predicting a specific observable and do
not, in general, yield a latent representation tailored to the observable.

To overcome this limitation, we first introduce an
\emph{observable-augmented Koopman operator}, which extends the classical
Koopman framework to characterize the joint evolution of the system
state and the observable. Building upon this operator, we then develop a
principled approach for constructing a low-dimensional latent mapping
that supports closed dynamical evolution while retaining the information
required for predicting the future observable.

\section{Theory}\label{sec:theory}
\subsection{Observable-augmented Koopman operators}

To characterize the joint evolution of the system state and the observable, we
extend the domain of the classical Koopman operator from state observables
defined on $\mathbb X$ to functions defined on the product space
$\mathbb O\times\mathbb X$. Accordingly, for any
$f:\mathbb O\times\mathbb X\rightarrow\mathbb R$, we define the
observable-augmented Koopman operator as
\[
{\mathcal K}_O^{\tau}f(x)
=
\mathbb{E}\!\left[
f(O_{t+\tau},X_{t+\tau})
\,\middle|\,
X_t=x
\right].
\]
It follows immediately from the definition that
$\mathcal K_O^\tau$ coincides with the classical Koopman operator
$\mathcal K^\tau$ on observables $f$ that depend only on the state
variable.

In this work, we focus on the case where
$\mathcal K_O^\tau$ is an HS operator from
$\mathcal L^2(\mathbb O\times\mathbb X,\rho_O\otimes\rho_X)$
to $\mathcal L^2(\mathbb X,\rho_X)$.
Here, $\rho_X$ and $\rho_O$ denote the marginal probability
densities of $X_t$ and $O_{t+\tau}$, respectively, averaged
over all admissible time indices and trajectories.
Their precise definitions are provided in
Appendix~\ref{app:distribution}, while two sufficient conditions
for $\|\mathcal K_O^\tau\|_{\mathrm{HS}}<\infty$ are given in
Appendix~\ref{app:hs-condition}. It is worth pointing out that the HS assumption generally excludes deterministic observables taking
values in a continuous space. An extension of the present
theoretical framework to such cases is left for future work.

\subsection{Observable-oriented invariant subspaces}\label{sec:invariant}

Based on the above discussion, we now turn to the central problem of
identifying a latent representation of the state
$\xi(X_t)=\bigl(\xi_1(X_t),\ldots,\xi_m(X_t)\bigr)^\top$
that retains the dynamical information required to characterize the
future evolution of both the latent representation itself and the observable. To formulate the desired properties of
such a representation, we assume that
\[
\mathbb U_\xi
=
\operatorname{span}(\xi_1,\ldots,\xi_m)
\subset \mathcal L^2(\mathbb X,\rho_X),
\]
and define the orthogonal projection
$\mathcal U_\xi:\mathcal L^2(\mathbb X,\rho_X)\mapsto\mathbb U_\xi$ by
\[
\mathcal U_\xi f
=
\underset{\widehat f\in\mathbb U_\xi}{\arg\min}\,
\|\widehat f-f\|_{\rho_X}^2,
\qquad
f\in \mathcal L^2(\mathbb X,\rho_X).
\]
The projection operator $\mathcal U_\xi$ can be naturally extended to
functions in
$\mathcal L^2(\mathbb O\times\mathbb X,\rho_O\otimes\rho_X)$ by applying it to
the state dependence of the function while keeping the observable variable
fixed. More precisely, we define
\begin{equation}
\bigl(\mathcal U_{O, \xi} f\bigr)(o,x)
=
\bigl[\mathcal U_\xi\bigl(f(o,\cdot)\bigr)\bigr](x),
\label{eq:projection-extended}
\end{equation}
for each fixed value of $o\in\mathbb O$. Thus, there exists a coefficient function
$c:\mathbb O\rightarrow\mathbb R^m$ such that $\mathcal U_{O,\xi} f(o,x)=c(o)^\top\xi(x)$.

We call $\mathbb U_\xi$ an $\epsilon$-observable-oriented invariant
subspace if
\begin{equation}
\label{eq:ideal-projection}
\left\|
\mathcal U_\xi \mathcal K_O^\tau \mathcal U_{O,\xi}
-
\mathcal K_O^\tau \mathcal U_{O,\xi}
\right\|_{\mathrm{HS}}
\le \epsilon.
\end{equation}
\begin{odmdgptthree}
To understand the meaning of this condition, we consider the ideal case in which exact invariance holds, i.e., $\epsilon=0$, with
\begin{equation}\label{eq:ideal-constant}
\mathcal U_\xi\mathds 1=\mathds 1,
\end{equation}
where $\mathds 1(x)=1$ for all $x\in\mathbb X$. Without loss of generality, we may choose $\xi_1=\mathds 1$. Under these assumptions, exact invariance applied to $h(o)\xi_j(x)$ for each $j=1,\ldots,m$ and any $h\in\mathcal L^2(\mathbb O,\rho_O)$ yields a matrix $G_h\in\mathbb R^{m\times m}$ such that
\begin{equation}\label{eq:Gh}
\mathbb E[h(O_{t+\tau})\xi(X_{t+\tau})\mid X_t=x]
=G_h^\top\xi(x).
\end{equation}
Two important consequences follow. First, taking $h(o)\equiv 1$ gives $G=G_h$ and recovers the linear conditional-mean dynamics of $\xi$ in \eqref{eq:init-closure}. Second, since $\xi_1=\mathds 1$, the above relation gives
\[
\mathbb E[h(O_{t+\tau})\mid X_t=x]
=e_1^\top G_h^\top\xi(x),
\]
showing that the conditional expectation of a square-integrable function of the one-step future observable is linear in the current representation.

We next show that an exactly invariant representation $\xi$ also enables multi-step prediction of observables. For example, consider the prediction of $h_1(O_{t+\tau})h_2(O_{t+2\tau})$. By the result above, we have $\mathbb E[h_2(O_{t+2\tau})\mid X_{t+\tau}]=e_1^\top G_{h_2}^\top\xi(X_{t+\tau})$. Conditioning first on the full history through $t+\tau$ and using the assumptions in Section~\ref{sec:problem-setting}, we obtain
\[
\mathbb E[h_1(O_{t+\tau})h_2(O_{t+2\tau})\mid X_t=x]
=e_1^\top G_{h_2}^\top G_{h_1}^\top\xi(x).
\]
Repeating this argument recursively gives
\begin{equation}\label{eq:pred-multisteps}
\mathbb E\!\left[\prod_{\ell=1}^k h_\ell(O_{t+\ell\tau})\mid X_t=x\right]
=e_1^\top G_{h_k}^\top\cdots G_{h_1}^\top\xi(x),
\qquad h_\ell\in\mathcal L^2(\mathbb O,\rho_O).
\end{equation}
More generally, if a function $h(O_{t+\tau},\ldots,O_{t+k\tau})$ can be expressed as a linear combination of products of functions of individual observables, its conditional expectation can be obtained by taking the same linear combination of the corresponding multi-step predictions.

The following theorem extends these results to approximate invariance with $\epsilon>0$, establishing approximate conditional-mean closure and prediction of general functions of the future observable sequence.
\end{odmdgptthree}

\begin{theorem}
\label{thm:otica-properties}
Assume that $\xi_i\in \mathcal L^2(\mathbb X,\rho_X)$ for $i=1,\ldots,m$, $\mathcal K_O^\tau$ is an HS operator, and (\ref{eq:ideal-projection}, \ref{eq:ideal-constant}) hold. Then $\xi$ satisfies the following:
\begin{enumerate}
\item 
There exists $G\in\mathbb R^{m\times m}$ such that
\begin{equation}
\left\Vert r_{c}\right\Vert _{\rho_{X}}^{2}\le\epsilon^2 \mathbb{E}_{\rho_{X}}\left[\left\Vert \xi(X)\right\Vert ^{2}\right],
\label{eq:thm-closure}
\end{equation}
where
\[
r_c(x)=\left\Vert\mathbb E[\xi(X_{t+\tau})\mid X_t=x] - G^\top\xi(x)\right\Vert.
\]

\item 
For $h\in \mathcal L^2(\mathbb O^s,\rho_O^{\otimes s})$ with $s\ge 1$, there exists $b\in\mathbb R^m$ such that
\begin{equation}
\left\Vert r_{p}\right\Vert _{\rho_{X}}\le s\epsilon \|\mathcal{K}_O^\tau\|^{s-1} \|h\|_{\rho_O^{\otimes s}},
\label{eq:thm-pred}
\end{equation}
where $\|\mathcal{K}_O^\tau\|\le\|\mathcal{K}_O^\tau\|_{\mathrm{HS}}$ and
\[
r_p(x)=\mathbb E[h(O_{t+\tau},\ldots,O_{t+s\tau})\mid X_t=x] - b^\top\xi(x).
\]
\end{enumerate}
\end{theorem}
\begin{proof}
See Appendix \ref{app:proof-thm}.
\end{proof}

\begin{remark}
It is worth pointing out that Assumption~\eqref{eq:ideal-constant} is necessary for predicting the observable. 
Otherwise, if $\gptthree{\mathds 1}\notin\mathbb U_\xi$, then for any
$h\in L^2(\mathbb O^k,\rho_O^{\otimes k})$ and $c'\neq 0$, the conditional
expectations of $h(O_{t+\tau},\ldots,O_{t+k\tau})$ and
$h(O_{t+\tau},\ldots,O_{t+k\tau})+c'$ cannot be simultaneously represented
as linear combinations of $\xi(X_t)$ even if $\epsilon=0$.
\end{remark}

The following example illustrates a typical scenario where the assumptions of Theorem~\ref{thm:otica-properties} hold: When a Markov process contains an independent subprocess and the observable depends solely on it, one can construct a latent representation $\xi$ as a function of the subprocess state that ideally satisfies \eqref{eq:ideal-projection} and \eqref{eq:ideal-constant}.

\begin{example}\label{exa:independent-Markov}
Let $\{X_t\}$ be a Markov process with state decomposition
$X_t=(Y_t,Z_t)$, where $\{Y_t\}$ and $\{Z_t\}$ are independent
subprocesses. Assume that $\{Z_t\}$ admits a transition density
$\tilde p_\tau(z,z')$ satisfying
\begin{eqnarray*}
\mathbb{P}(Z_{t+\tau}\in\mathbb{B}_{Z}\mid X_{t}=(y,z)) & = & \mathbb{P}(Z_{t+\tau}\in\mathbb{B}_{Z}\mid Z_{t}=z)\\
 & = & \int_{\mathbb{B}_{Z}}\tilde{p}_{\tau}(z,z')\mathrm{d}z'
\end{eqnarray*}
Furthermore, assume that the Koopman operator
$\tilde{\mathcal K}^\tau$ associated with $\{Z_t\}$,
defined by
$\tilde{\mathcal K}^\tau f(z)
=\mathbb E[f(Z_{t+\tau})\mid Z_t=z]$,
has exactly $m$ nonzero singular values, with corresponding
left singular functions $\psi_1,\ldots,\psi_m$.
Suppose also that the conditional distribution of the observable
depends only on $Z_t$, i.e.,
\begin{eqnarray*}
\mathbb{P}(O_{t}\in\mathbb{A}\mid X_{t}=(y,z)) & = & \mathbb{P}(O_{t}\in\mathbb{A}\mid Z_{t}=z)\\
 & = & \int_{\mathbb{A}}\tilde{q}(z,o)\mathrm{d}o
\end{eqnarray*}
where $\tilde q(z,o)$ denotes the conditional density of
$O_t$ given $Z_t=z$.
Then the representation
\[
\xi(x)=
\bigl(\psi_1(z),\ldots,\psi_m(z)\bigr)^\top,
\qquad \text{for } x=(y,z),
\]
satisfies \eqref{eq:ideal-projection} and
\eqref{eq:ideal-constant} with $\epsilon=0$.
The proof is given in Appendix~\ref{app:independent-Markov}.
Notably, this construction does not depend on the relative
timescales of the two subprocesses. In particular, the
observable-relevant subprocess $\{Z_t\}$ may evolve faster than
$\{Y_t\}$, as illustrated in Section~\ref{sec:numerical}.
\end{example}

For any $\xi$ with linearly independent components and
$\gptthree{\mathds 1}\in\mathbb U_\xi$, Gram--Schmidt orthogonalization can be
applied to construct an equivalent representation
$\xi^{\mathrm{new}}=(\gptthree{\mathds 1},\xi_2^{\mathrm{new}},\ldots,
\xi_m^{\mathrm{new}})^\top$ with orthonormal components.
Therefore, without loss of generality, we can restrict $\xi$ to satisfy
$\xi_1=\gptthree{\mathds 1}$ and orthonormality, and identify approximate
observable-oriented invariant subspaces through the variational problem
\begin{equation}\label{eq:functional-variational}
\begin{aligned}
\min_{\xi}\;&
\|\mathcal U_\xi \mathcal K_O^\tau \mathcal U_{O,\xi}
-\mathcal K_O^\tau \mathcal U_{O,\xi}\|_{\mathrm{HS}}^2
\\
\mathrm{s.t.}\;&
\mathbb E_{\rho_X}[\xi(X)\xi(X)^\top]=I,
\quad
\xi_1=\gptthree{\mathds 1}.
\end{aligned}
\end{equation}
In the next section, we develop a data-driven framework for approximating $\mathcal K_O^\tau$ and optimizing $\xi$.

\section{Data-driven approximation}\label{sec:data-driven}

In this section, we present the ODMD method, which uses trajectory data to approximately solve the variational problem
\eqref{eq:functional-variational} introduced in the previous section.
We describe the steps of the method below using a simulated trajectory of states and observables,
$\{(x_0,o_0),(x_1,o_1),\ldots,(x_T,o_T)\}$, as an example. The extension to multiple trajectories is straightforward.

\begin{enumerate}
\item \label{step:odmd-prepare}
\textbf{Prepare the data and whiten the dictionaries.}
Choose the lag $\tau$, the reduced dimension $m$ (including the
constant coordinate), and dictionaries $\chi:\mathbb X\mapsto \mathbb R^{m_X}$ and $\gamma:\mathbb O\mapsto \mathbb R^{m_O}$ for the
state and the observable, respectively.
Collect all triples $\{(x_t,x_{t+\tau},o_{t+\tau})\}_{t=0}^{T-\tau}$ from the
\gptthree{training trajectory.}
Whiten $\chi$ using samples $\{x_t\}_{t=0}^{T-\tau}$ and $\gamma$ using the
samples $\{o_t\}_{t=\tau}^{T}$,
so that their components are orthonormal in the sense of
\[
\frac{1}{T-\tau+1}\sum_{t=0}^{T-\tau}\chi(x_t)\chi(x_t)^\top=I,\quad \frac{1}{T-\tau+1}\sum_{t=\tau}^{T}\gamma(o_t)\gamma(o_t)^\top=I
\]
with
\gptthree{$\chi_1=\mathds 1$ and $\gamma_1(o)\equiv 1$} (see Appendix~\ref{app:implementation}).

\item \label{step:odmd-estimate}
\textbf{Estimate the operator.}
For each feature $\gamma_i$ in the observable dictionary, compute
\[
K_{i}=\frac{1}{T-\tau+1}\sum_{t=0}^{T-\tau}\gamma_{i}(o_{t+\tau})\chi(x_{t})\chi(x_{t+\tau})^{\top}\gptthree{.}
\]
Because the whitened
state dictionary $\chi$ is empirically orthonormal, this expression solves
the least-squares problem
$
\min_{K_{i}}\sum_{t=0}^{T-\tau}\left\Vert \gamma_{i}(o_{t+\tau})\chi(x_{t+\tau})-K_{i}^{\top}\chi(x_{t})\right\Vert^{\gptthree{2}}.
$
The matrices $K_i$ collectively provide a Galerkin approximation
of the observable-augmented Koopman operator $\mathcal K_O^\tau$ (see Appendix~\ref{app:Galerkin}).

\item \label{step:odmd-fit}
\textbf{Fit the subspace.}
With the matrices $K_i$ fixed, determine a matrix
$U\in\mathbb R^{m_X\times m}$ by minimizing
\[
\sum_{i=1}^{m_O}
\left\|(I-UU^\top)K_iU\right\|_{\mathrm{Frob}}^2
\]
subject to $U^\top U=I$ and the constraint that the first column
of $U$ is $\gptthree{e_1}$.
This optimization problem provides a finite-dimensional algebraic
representation of the variational problem
\eqref{eq:functional-variational}, using the operator approximation
constructed in Step~\ref{step:odmd-estimate}.
\gptthree{We solve this problem using first-order Riemannian
optimization, as detailed in Appendix~\ref{app:optimization-algorithm}.}

\item \label{step:odmd-return}
\textbf{Finalize the representation.}
For a new state $x$, compute
$\xi(x)=U^\top\chi(x)$ using the matrix $U$ fitted in
Step~\ref{step:odmd-fit} and the whitened state dictionary $\chi$
obtained in Step~\ref{step:odmd-prepare}.
By construction, the first component of $\xi(x)$ is always equal to $1$.
\gptthree{In our experiments, we rotate and reorder the nonconstant
coordinates using \eqref{eq:xi-tilde}. The resulting order reflects
their importance for predicting the products of future observable
features and future reduced coordinates.}
This transformation does not change the subspace
$\mathbb U_\xi$.
\end{enumerate}

We next explain the derivation and implementation of these steps.
Section~\ref{sec:edmd} explains how whitening the dictionaries in
Step~\ref{step:odmd-prepare} leads to the sample-based estimate of $\mathcal K_O^\tau$
constructed in Step~\ref{step:odmd-estimate}.
Section~\ref{sec:odmd-subspace} derives the finite-dimensional
residual minimized in Step~\ref{step:odmd-fit} and describes the
rotation and reordering of the nonconstant coordinates in
Step~\ref{step:odmd-return}.
Moreover, Section~\ref{sec:prediction-with-representation} describes how the
learned representation is used to predict future observables and
reduced coordinates, and Section~\ref{comparison} compares ODMD with related
methods.

\subsection{Approximation of observable-augmented Koopman operators}\label{sec:edmd}

Similar to the classical Koopman operator, the observable-augmented Koopman
operator admits a data-driven approximation from one or more
trajectories of states and observables.

Let
$\chi(x)=(\chi_1(x),\ldots,\chi_{m_X}(x))^\top$ and
$\gamma(o)=(\gamma_1(o),\ldots,\gamma_{m_O}(o))^\top$
be two sets of dictionary functions in
$\mathcal L^2(\mathbb X,\rho_X)$ and
$\mathcal L^2(\mathbb O,\rho_O)$, respectively. A finite-dimensional approximation of
$\mathcal K_O^\tau$ can be characterized as
\begin{equation}
\mathbb{E}\!\left[
\gamma(O_{t+\tau})\otimes
\chi(X_{t+\tau})
\,\middle|\,
X_t=x
\right]
\mathrel{\approx}
K^\top\chi(x),
\label{eq:augmented-edmd}
\end{equation}
or, equivalently,
\[
\mathbb{E}\!\left[
\gamma_i(O_{t+\tau})\,
\chi(X_{t+\tau})
\,\middle|\,
X_t=x
\right]
\mathrel{\approx}
K_i^\top\chi(x),
\qquad
i=1,\ldots,m_O,
\]
where $\otimes$ denotes the Kronecker product and
$K=(K_1,\ldots,K_{m_O})\in\mathbb R^{m_X\times(m_Om_X)}$.
The coefficient matrix $K$ in \eqref{eq:augmented-edmd} can be obtained
by solving the least-squares problem
\begin{equation}\label{eq:least-squares-K}
\min_K
\mathbb E\left[
\left\|
\gamma(O_{t+\tau})\otimes\chi(X_{t+\tau})
-
K^\top\chi(X_t)
\right\|^2
\right],
\end{equation}
where the expectation is taken with respect to the joint distribution
of $(X_t,X_{t+\tau},O_{t+\tau})$ with $X_t\sim\rho_X$.

Based on this approximation, for any
$f\in\mathcal L^2(\mathbb O\times\mathbb X,\rho_O\otimes\rho_X)$,
we can project $f$ onto the subspace spanned by
$\{\gamma_i(o)\chi_j(x)\vert 1\le i\le m_O,1\le i\le m_X\}$ as
\[
f(o,x)
\approx
\sum_{i=1}^{m_O}\sum_{j=1}^{m_X}
c_{ij}\gamma_i(o)\chi_j(x),
\]
and the action of $\mathcal K_O^\tau$ is correspondingly approximated by
\[
\mathcal K_O^\tau f(x)
\approx
\sum_{i=1}^{m_O}
(c_{i1},c_{i2},\ldots,c_{im_X})
K_i^\top\chi(x).
\]
This finite-dimensional approximation can also be interpreted as a
Galerkin approximation of $\mathcal K_O^\tau$. A detailed analysis of the Galerkin interpretation is provided in
Appendix \ref{app:Galerkin}.

For the remainder of this paper, and for the sake of both theoretical
analysis and computational convenience, we further assume that the
selected dictionary functions are orthonormal and include the constant function, i.e.,
\begin{equation}
\begin{array}{c}
\mathbb{E}_{X\sim\rho_X}\!\left[\chi(X)\chi(X)^\top\right]=I,
\qquad
\mathbb{E}_{O\sim\rho_O}\!\left[\gamma(O)\gamma(O)^\top\right]=I,\\[1mm]
\gptthree{\chi_1=\mathds 1,}\qquad
\gptthree{\gamma_1(o)\equiv 1.}
\end{array}
\label{eq:basis-constraint}
\end{equation}
Under this assumption, the optimal solution to \eqref{eq:least-squares-K} is
\begin{equation}\label{eq:optimal-K}
K=\mathbb{E}\left[\chi(X_{t})\left(\gamma(O_{t+\tau})\otimes\chi(X_{t+\tau})\right)^{\top}\right].
\end{equation}
(See Appendix \ref{app:Galerkin} for proof.)

The expression in \eqref{eq:optimal-K} provides a direct way to
estimate the matrices $K_i$ from trajectory data.
In Step~\ref{step:odmd-prepare} of ODMD, we whiten the dictionaries
using the training samples to enforce the empirical counterparts
of the orthonormality conditions in \eqref{eq:basis-constraint}.
We then replace the expectation in \eqref{eq:optimal-K} with an
empirical average over the valid lagged triples, yielding the
estimators used in Step~\ref{step:odmd-estimate}.
The details of the whitening procedure are given in
Appendix~\ref{app:implementation}.

\subsection{Learning the observable-oriented invariant subspace}
\label{sec:odmd-subspace}

To derive the subspace objective in Step~\ref{step:odmd-fit} of ODMD, we replace $\mathcal K_O^\tau$ in \eqref{eq:functional-variational} with its finite-dimensional approximation \eqref{eq:augmented-edmd} and write the reduced coordinates as
\[
\xi = U^\top \chi.
\]
Without loss of generality, we require the columns of $U$ to be orthonormal, so that the components of $\xi$ are orthonormal.

According to \eqref{eq:augmented-edmd}, we can approximate the conditional mean of $\gamma_i(O_{t+\tau})\xi(X_{t+\tau})$ given $X_t=x$ by $(K_iU)^\top\chi(x)$. Its decomposition into the projection onto $\mathbb U_\xi$ and the corresponding residual is given by
\begin{equation}\label{eq:finite-dimensional-residual}
(K_iU)^\top\chi(x)
=
(U^\top K_iU)^\top\xi(x)+\Delta_i^\top\chi(x),
\qquad
\Delta_i=(I-UU^\top)K_iU.
\end{equation}
Here, $U^\top K_iU$ provides a finite-dimensional counterpart of $G_{\gamma_i}$ in Section~\ref{sec:invariant} (see \eqref{eq:Gh}), and $\Delta_i$ contains the coefficients of the projection residuals outside $\mathbb U_\xi$. In particular, when the model \eqref{eq:augmented-edmd} exactly represents $\mathcal K_O^\tau$, $\Delta_i^\top\chi(x)$ is precisely the error in approximating the conditional mean of $\gamma_i(O_{t+\tau})\xi(X_{t+\tau})$ by $(U^\top K_iU)^\top\xi(x)$.

In particular, since $\gamma_1(o)\equiv 1$, $\Delta_1$ characterizes the error in the linear reduced dynamics $\mathbb E[\xi(X_{t+\tau})\mid X_t=x]\approx G^\top\xi(x)$, with $G=U^\top K_1U$. Similarly, since $\xi_1=\mathds 1$, the first column of $\Delta_i$ characterizes the error in predicting $\gamma_i(O_{t+\tau})$ using $e_1^\top(U^\top K_iU)^\top\xi(x)$. More generally, when predicting products of observable features at multiple time steps, such as $\prod_{\ell=1}^k\gamma_{i_\ell}(O_{t+\ell\tau})$, or linear combinations of such products, using the matrix-product formula \eqref{eq:pred-multisteps} with $G_{\gamma_i}=U^\top K_iU$, the prediction errors are also governed by the residuals $\Delta_i$.

We therefore minimize the total squared projection residual $\sum_{i=1}^{m_O}\|\Delta_i\|_{\mathrm{Frob}}^2$, as defined through \eqref{eq:finite-dimensional-residual}, subject to orthonormality and the constant-coordinate constraint:
\begin{equation}\label{eq:residual}
\begin{aligned}
\min_{U}\quad &
\sum_{i=1}^{m_O}
\left\|(I-UU^\top)K_iU\right\|_{\mathrm{Frob}}^2\\
\mathrm{s.t.}\quad &
U^\top U=I,\qquad Ue_1=e_1.
\end{aligned}
\end{equation}
The second constraint ensures that $\xi_1=\mathds 1$. Appendix~\ref{app:residual-exact-equivalence} shows that, when the model \eqref{eq:augmented-edmd} exactly represents $\mathcal K_O^\tau$ and the components of $\xi$ are restricted to $\operatorname{span}(\chi)$, the constraints and objective functions of \eqref{eq:residual} and the variational problem \eqref{eq:functional-variational} are equivalent.

Unlike invariant subspace identification for the full-state Koopman
operator, the optimal $U$ cannot be obtained directly through an
eigenvalue or singular value decomposition. In this paper,
\eqref{eq:residual} is solved iteratively using first-order Riemannian optimization, as detailed in Appendix~\ref{app:optimization-algorithm}.

\begin{remark}
In general, for any $\xi=U^\top\chi$ satisfying the constraints in \eqref{eq:residual},
the absolute difference between the square roots of the objectives in
\eqref{eq:residual} and \eqref{eq:functional-variational}
is bounded by the HS norm of the approximation error of
$\mathcal K_O^\tau$ (see Appendix~\ref{app:residual-error-equivalence}).
Consequently, if this approximation error is sufficiently small
and the optimal objective value of \eqref{eq:residual} is sufficiently close to
zero, the resulting $\mathbb U_\xi$ remains an approximate
observable-oriented invariant subspace.
This comparison uses population inner products. Relating the
residual computed from trajectory data to the population invariance
residual in Theorem~\ref{thm:otica-properties} also requires accounting
for matrix estimation and empirical whitening, which we leave for
future work.
\end{remark}

Solving \eqref{eq:residual} gives a fitted subspace
$\mathbb U_\xi=\operatorname{span}(U^\top\chi)$.
An orthogonal transformation of the nonconstant coordinates
preserves the residual and the fitted subspace.
Step~\ref{step:odmd-return} of ODMD uses this freedom to choose the basis
for the final representation, given by
\begin{equation}\label{eq:xi-tilde}
\tilde\xi
=
(\gptthree{\mathds 1},\tilde\xi_2,\ldots,\tilde\xi_m)^\top
=
\begin{pmatrix}
1 & \mathbf 0^\top\\
\mathbf 0 & R^\top
\end{pmatrix}
\xi.
\end{equation}
Here, $R\in\mathbb R^{(m-1)\times(m-1)}$ is an orthogonal matrix
obtained from the eigendecomposition
\[
\tilde U^\top
\left(
\sum_{i=1}^{m_O}K_iUU^\top K_i^\top
\right)
\tilde U
=
R\Sigma R^\top,
\]
where $\Sigma=\operatorname{diag}(\sigma_2,\ldots,\sigma_m)$ with
$\sigma_2\geq\cdots\geq\sigma_m$, and $\tilde U$
consists of the last $m-1$ columns of $U$.

The significance of this transformation can be seen from the following
property. Suppose that the approximation of $\mathcal K_O^\tau$
introduced in Section~\ref{sec:edmd} is exact and that
$\xi=U^\top\chi$ solves \eqref{eq:residual} with a zero objective
value. Then,
\begin{eqnarray}
\sum_{k=2}^{m}\sigma_{k}\left(\tilde{\xi}_{k}(x)-\tilde{\xi}_{k}(x')\right)^{2} & = & \Bigl\Vert\mathbb{E}\left[\gamma(O_{t+\tau})\otimes\xi(X_{t+\tau})\mid X_{t}=x\right]\nonumber \\
 &  & -\mathbb{E}\left[\gamma(O_{t+\tau})\otimes\xi(X_{t+\tau})\mid X_{t}=x'\right]\Bigl\Vert^{2},\label{eq:observable-distance}
\end{eqnarray}
for any $x,x'\in\mathbb X$.
A proof is provided in
Appendix~\ref{app:proof-observable-distance}. This equation
shows that the weighted Euclidean distance between
$\tilde\xi(x)$ and $\tilde\xi(x')$ reflects the difference
between $x$ and $x'$ in predicting the future values of functions in
$\operatorname{span}\{\gamma\otimes\xi\}$ at lag time $\tau$.
Furthermore, excluding the trivial constant component, the components
of $\tilde\xi$ are ordered according to their importance in
predicting these future values, as quantified by
$\sigma_2,\ldots,\sigma_m$.

\subsection{Prediction with the learned representation}
\label{sec:prediction-with-representation}

Once $\xi$ has been learned, we can use $\xi(X_t)$ to predict both functions of future observables and future reduced coordinates. For simplicity, throughout this section and the following sections, we use $\mathbb E_{\mathrm{data}}$ to denote empirical averages over valid samples. For lagged quantities, each sample consists of states and observables from the same trajectory at the specified lag or prediction horizon.

One way to use the learned ODMD representation to predict the conditional expectation of a function $h(O_{t+\tau},\ldots,O_{t+k\tau})$ of the future observable sequence is as follows. We first approximate $h$ by linear combinations of products of the form $\prod_{\ell=1}^k\gamma_{i_\ell}(o_\ell)$. Then, we apply the multi-step prediction formula \eqref{eq:pred-multisteps} to each such product, replacing $G_{\gamma_i}$ with its finite-dimensional counterpart $U^\top K_iU$ from Section~\ref{sec:odmd-subspace}, and combine the resulting predictions using the corresponding coefficients. This yields a readout of the form $b^\top\xi(x)$ for the conditional expectation of $h(O_{t+\tau},\ldots,O_{t+k\tau})$ given $X_t=x$.

In our experiments, for computational convenience, we instead fit the readout directly from trajectory data. For instance, given a set $\mathbb A\subseteq\mathbb O$, we solve
\[
\hat b
=
\arg\min_b \mathbb E_{\mathrm{data}}\!\left[
\left(\mathbf{1}_{\{O_{t+k\tau}\in\mathbb A\}}
-b^\top\xi(X_t)\right)^2
\right].
\]
The resulting readout $\hat b^\top\xi(x)$ provides an estimate of
$\mathbb P(O_{t+k\tau}\in\mathbb A\mid X_t=x)$. We fit a separate readout for each prediction horizon $k\tau$.

Regarding the reduced dynamics defined in \eqref{eq:init-closure}, Section~\ref{sec:invariant} introduces the one-step matrix $G=G_h$ with $h(o)\equiv 1$. The corresponding finite-dimensional matrix is given by $U^\top K_1U$ in Section~\ref{sec:odmd-subspace}. Under exact conditional-mean closure, iteration yields $\mathbb E[\xi(X_{t+k\tau})\mid X_t=x]=(G^k)^\top\xi(x)$. In the numerical experiments, we fit the matrices directly from trajectory data. Specifically, we fit $\hat G$ at lag $\tau$ and compare its power $\hat G^k$ with the matrix $\widehat{G^k}$ fitted directly at lag $k\tau$:
\[
\hat G
=
\arg\min_A \mathbb E_{\mathrm{data}}\!\left[
\|\xi(X_{t+\tau})-A^\top\xi(X_t)\|^2
\right],
\]
\[
\widehat{G^k}
=
\arg\min_A \mathbb E_{\mathrm{data}}\!\left[
\|\xi(X_{t+k\tau})-A^\top\xi(X_t)\|^2
\right],
\qquad \text{for }k>1.
\]

Section~\ref{sec:numerical} evaluates observable prediction and assesses the consistency of the reduced linear dynamics across lag times by comparing $\hat G^k$ with $\widehat{G^k}$.

\subsection{Comparison with related methods}\label{comparison}

\textbf{Comparison with EDMD.}
In the operator-approximation step, ODMD adopts a least-squares Galerkin formulation analogous to EDMD \cite{Williams_JNS_2015_EDMD} to construct a finite-dimensional operator representation from trajectory data. However, the two methods differ in the operators being approximated and the objectives of subspace identification. Standard EDMD approximates the Koopman operator acting on state observables, with its spectral properties typically analyzed through eigendecomposition of the resulting matrix. In contrast, ODMD approximates the observable-augmented Koopman operator using tensor-product dictionary functions of the observable and the state. Since $\mathcal{K}_O^\tau$ maps functions on the product space to functions on the state space, the desired observable-oriented invariant subspaces cannot be identified by a standard eigendecomposition of this operator. Moreover, a singular value decomposition does not directly enforce the required invariance condition. ODMD therefore identifies these subspaces by minimizing the invariance residual \eqref{eq:residual} through Riemannian optimization on the Grassmann manifold.

\textbf{Comparison with VAMP.}
Both VAMP \cite{Wu_Noé_JNS_2020} and ODMD employ variational principles to identify low-dimensional subspaces from dynamical data, but their optimization objectives differ fundamentally. When ideally maximized, VAMP scores identify the dominant singular components of the Koopman operator, yielding an optimal finite-rank approximation of the full-state Koopman operator in the HS norm, and the values of the dominant left singular functions can then serve as informative low-dimensional representations of the current state for predicting future state evolution (see Appendix \ref{app:vamp-prediction}). In contrast, ODMD does not seek a globally optimal low-rank approximation of the full-state dynamics. Instead, it minimizes an observable-oriented invariance residual that measures how much the observable-augmented evolution escapes the selected state-function subspace. This objective directly targets dynamical closure and multi-step predictability of the prescribed observable, with quantitative error bounds in terms of the invariance residual established in Theorem~\ref{thm:otica-properties}.

\textbf{Comparison with S-OnsagerNet.}
S-OnsagerNet \cite{Chen_NatComputSci_2024} addresses a closely related closure problem by learning additional latent coordinates that augment prescribed macroscopic observables, together with their reduced stochastic dynamics. It employs a PCA-ResNet architecture for coordinate learning and parameterizes the reduced dynamics as a continuous-time stochastic differential equation satisfying a generalized stochastic Onsager principle. This formulation incorporates physically motivated structure but restricts the reduced dynamics to a prescribed class of stochastic models.  In contrast, ODMD characterizes linear conditional-mean closure through invariant subspaces of the observable-augmented Koopman operator, without assuming a particular parametric form for the reduced dynamics.
Furthermore, ODMD allows the prescribed observable to be stochastic, with a conditional distribution depending on the microscopic state, and is formulated for general discrete- or continuous-state Markov processes.

\section{Numerical examples}\label{sec:numerical}
\subsection{Finite-state Markov chain}\label{sec:HMM}

We revisit the nine-state Markov chain of
Example~\ref{exa:guiding-nine-state}. The two independent components
in Fig.~\ref{fig:guiding-nine-state} have transition matrices
\[
P_Y=
\begin{pmatrix}
0.97 & 0.025 & 0.005\\
0.02 & 0.96 & 0.02\\
0.005 & 0.025 & 0.97
\end{pmatrix},
\qquad
P_Z=
\begin{pmatrix}
0.85 & 0.10 & 0.05\\
0.05 & 0.85 & 0.10\\
0.08 & 0.07 & 0.85
\end{pmatrix},
\]
where the $(i,j)$th entry gives the transition probability from state
$i$ to state $j$.

The observable $O_t$ follows
a Gaussian mixture distribution that depends only on $Z_t$:
\[
O_t\mid Z_t=i
\sim
E_{i1}\mathcal N(-0.5,1)
+
E_{i2}\mathcal N(0.5,1),
\]
where
\[
E=[E_{ij}]=
\begin{pmatrix}
0.85 & 0.15\\
0.40 & 0.60\\
0.10 & 0.90
\end{pmatrix}.
\]
These weights specify the conditional densities illustrated in
Fig.~\ref{fig:guiding-nine-state}.

The implied timescales of $\{Y_t\}$ and $\{Z_t\}$ are
$(+\infty,28.07,14.88)$ and $(+\infty,3.93,3.93)$, respectively,
where the two nontrivial eigenvalues of the transition matrix of $Z_t$
form a complex conjugate pair, resulting in identical implied
timescales (see Appendix~\ref{app:its}). Hence, the dynamics of $Y_t$ is substantially slower than that of
$Z_t$. As a consequence, the three leading eigenfunctions of the classical
Koopman operator of $\{X_t\}$ depend entirely on $Y_t$. These
eigenfunctions include the trivial constant eigenfunction and span a
slow invariant subspace of the Koopman operator.
We use this separation of timescales to test whether a learned
representation retains the predictive information carried by $Z_t$.

We generated ten independent trajectories of $(X_t,O_t)$,
each with $20{,}000$ time steps, and fitted ODMD separately to each
trajectory with $\tau=1$ and $m=3$. The construction of the
dictionary functions $\chi$ and $\gamma$ is described in
Appendix~\ref{app:dictionary}. For comparison, we also applied VAMP
with $\tau=1$ and $m=3$, using the same trajectory and
state dictionary $\chi$ as ODMD in each run (see
Appendix~\ref{app:vamp-implementation}).
Figs.~\ref{fig:hmm}(A,B) show the resulting nontrivial components
$\xi_2$ and $\xi_3$ obtained by ODMD, while $\xi_1=\gptthree{\mathds 1}$.
Both components are approximately functions of $Z_t$ alone, indicating
that ODMD successfully identifies the dynamical variables relevant to
the prediction of $O_t$, despite the faster dynamics of $Z_t$ compared
with $Y_t$. In contrast, Figs.~\ref{fig:hmm}(C,D) show the two
nontrivial dominant left singular functions $\xi_2$ and $\xi_3$
obtained by VAMP, which depend primarily on $Y_t$.
The two ODMD coordinates together distinguish the three states
of $Z_t$, recovering the dependence anticipated in
Example~\ref{exa:guiding-nine-state}.

\begin{figure}[!tbp]
    \centering
    \includegraphics[width=0.95\linewidth]{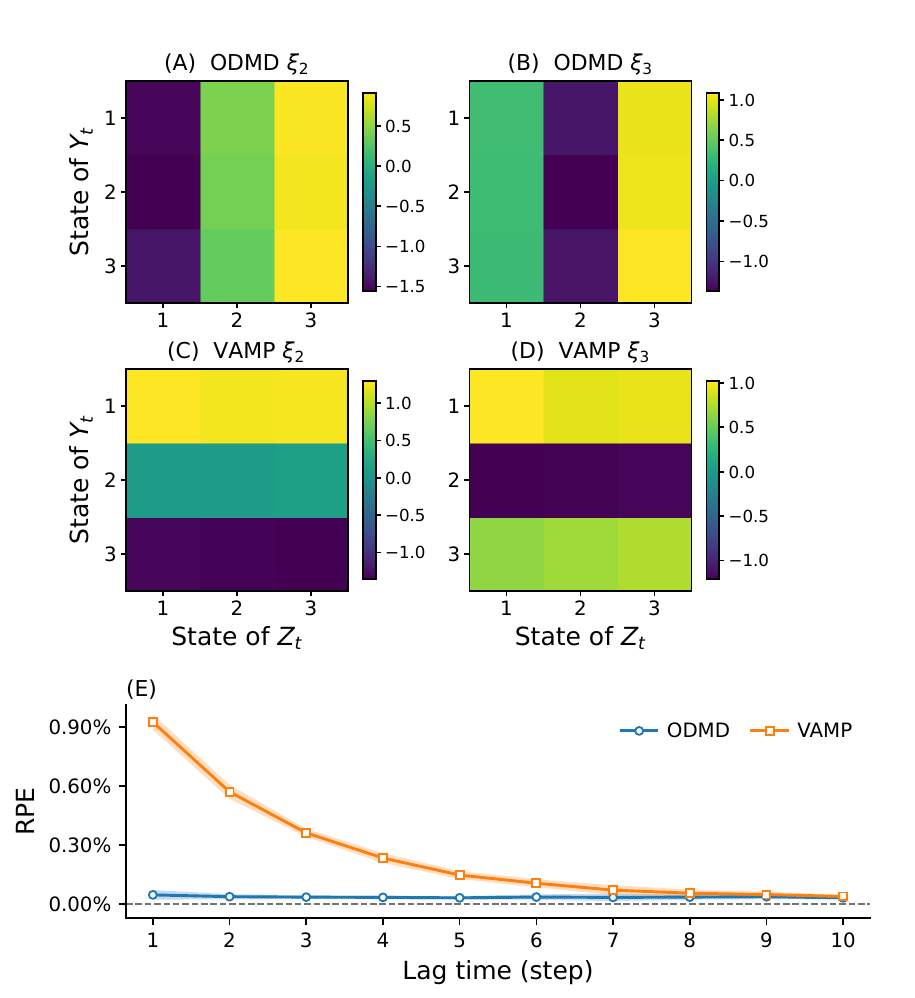}
    \caption{Learned representations and observable prediction in the finite-state Markov
chain example.
(A, B) Values of the nontrivial ODMD components $\xi_2$ and $\xi_3$
at each of the nine states $X_t=(Y_t,Z_t)\in\{1,2,3\}^2$.
(C, D) Values of the two nontrivial dominant left singular
functions $\xi_2$ and $\xi_3$ obtained by VAMP at the same states.
(E) RPE for ODMD and VAMP as a function of the prediction
horizon $k\tau$. Error bars are obtained from 10 independent
experiments, with the cluster centers for the observable fixed at
$(-1.85, -0.78, 0.07, 0.92, 1.96)$ across all experiments.}
    \label{fig:hmm}
\end{figure}

To evaluate the predictive performance of the ODMD representation
$\xi(X_t)$ for future values of the observable, we partition the observable space
$\mathbb O$ into 5 subsets
$\mathbb O_1,\ldots,\mathbb O_{5}$ using $k$-means clustering
and define
$
\gamma_{\mathrm{test}}(o)
=
\left(
\gptthree{\mathbf{1}}_{\{o\in\mathbb O_1\}},
\ldots,
\gptthree{\mathbf{1}}_{\{o\in\mathbb O_{5}\}}
\right)^\top
$.
We then compute the relative prediction error (RPE) at
prediction horizon $k\tau$, defined as
\begin{equation}
\label{eq:relative-prediction-error}
\mathrm{RPE}(k\tau)
=
\frac{
\displaystyle\min_{B}
\mathbb E_{\mathrm{data}}
\left[
\left\|
\gamma_{\mathrm{test}}(O_{t+k\tau})
-B^\top\xi(X_t)
\right\|^2
\right]
}{
\displaystyle\min_{B'}
\mathbb E_{\mathrm{data}}
\left[
\left\|
\gamma_{\mathrm{test}}(O_{t+k\tau})
-{B'}^\top\chi(X_t)
\right\|^2
\right]
}
-1,
\end{equation}
The $j$th columns of $B$ and $B'$ contain the least-squares
coefficients for predicting the indicator of $O_{t+k\tau}\in\mathbb O_j$
from $\xi(X_t)$ and $\chi(X_t)$, respectively.
For each trajectory and horizon $k\tau$, the empirical averages
use the valid prediction pairs $(X_t,O_{t+k\tau})$.
Both readouts are fitted and evaluated on the same valid pairs.
Further implementation details are provided in
Appendix~\ref{app:qoi-prediction-experiments}.
By construction, $\mathrm{RPE}(k\tau)\geq 0$,
since the components of $\xi$ lie in the span of those of $\chi$, and
the RPE is zero when the reduced representation $\xi$ is as
predictive of future distributions of the observable as the full state
dictionary $\chi$.
For comparison, we also compute the RPE using the three
dominant left singular functions (including the constant
function) obtained by VAMP as the components of $\xi$.
Fig.~\ref{fig:hmm}(E) shows the results for both methods.
Across different prediction horizons $k\tau$,
ODMD consistently achieves RPE values close to zero,
substantially lower than those of VAMP.

\subsection{Diffusion process with independent components}\label{sec:diffusion-1}

\begin{figure}[!tbp]
    \centering
    \includegraphics[width=0.9\linewidth]{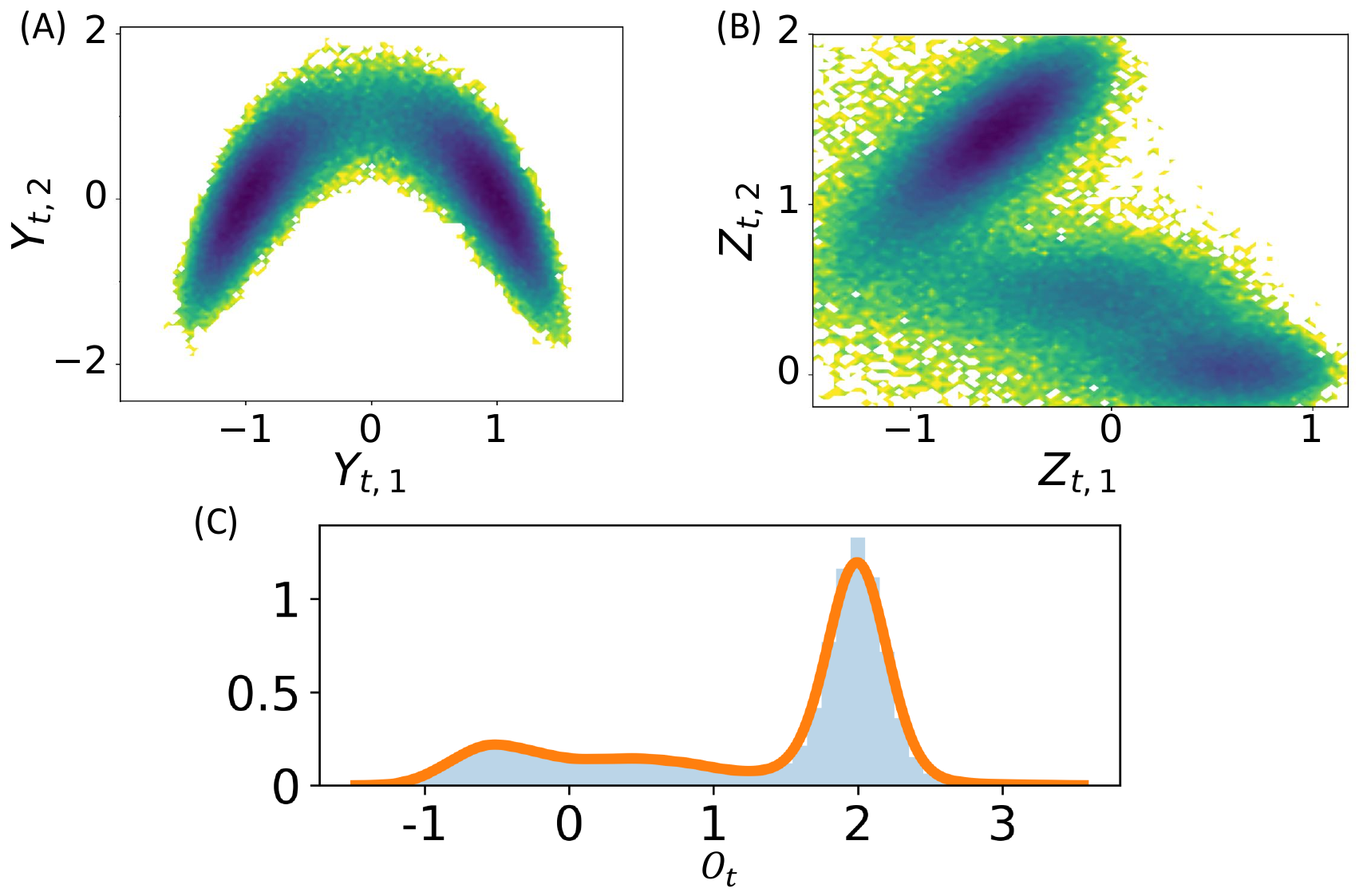}
    \caption{
    Free-energy landscapes and distribution of the observable for the four-dimensional diffusion process.
    (A) Free-energy landscape in the $(Y_{t,1},Y_{t,2})$ coordinates.
    (B) Free-energy landscape in the $(Z_{t,1},Z_{t,2})$ coordinates.
    (C) Distribution of the observable $O_t$, shown by the normalized histogram
    and kernel density estimate.
    }
    \label{fig:diffusion}
\end{figure}

We next consider a continuous-state example in which
$X_t=(Y_{t,1},Y_{t,2},Z_{t,1},Z_{t,2})$ comprises two independent
diffusion processes $Y_t=(Y_{t,1},Y_{t,2})$ and
$Z_t=(Z_{t,1},Z_{t,2})$, with simulation details provided in
Appendix~\ref{app:simulation}. The process $Y_t$ follows Brownian dynamics
in a two-well potential, while $Z_t$ follows Brownian dynamics governed
by the M\"uller potential. The corresponding free-energy landscapes
are shown in Figs.~\ref{fig:diffusion} (A,B). The implied timescales of
$Y_t$ are larger than those of $Z_t$, indicating that $Y_t$ evolves
more slowly than $Z_t$. (See Appendix \ref{app:its}.)
The observable is defined as
\[
O_t|X_t \sim \mathcal N(Z_{t,2}-Z_{t,1} , 0.01),
\]
and its distribution is shown in Fig.~\ref{fig:diffusion}(C).
Thus, although the slower dynamics is associated with $Y_t$, the observable
is determined by the faster process $Z_t$. We applied ODMD with $\tau=0.025 \mathrm{s}$
and $m=3$ to identify a low-dimensional observable-oriented representation.
For comparison, we also applied VAMP with the same lag time,
representation dimension, and state dictionary functions.

\begin{figure}[tbp]
    \centering
    \includegraphics[width=0.96\linewidth]{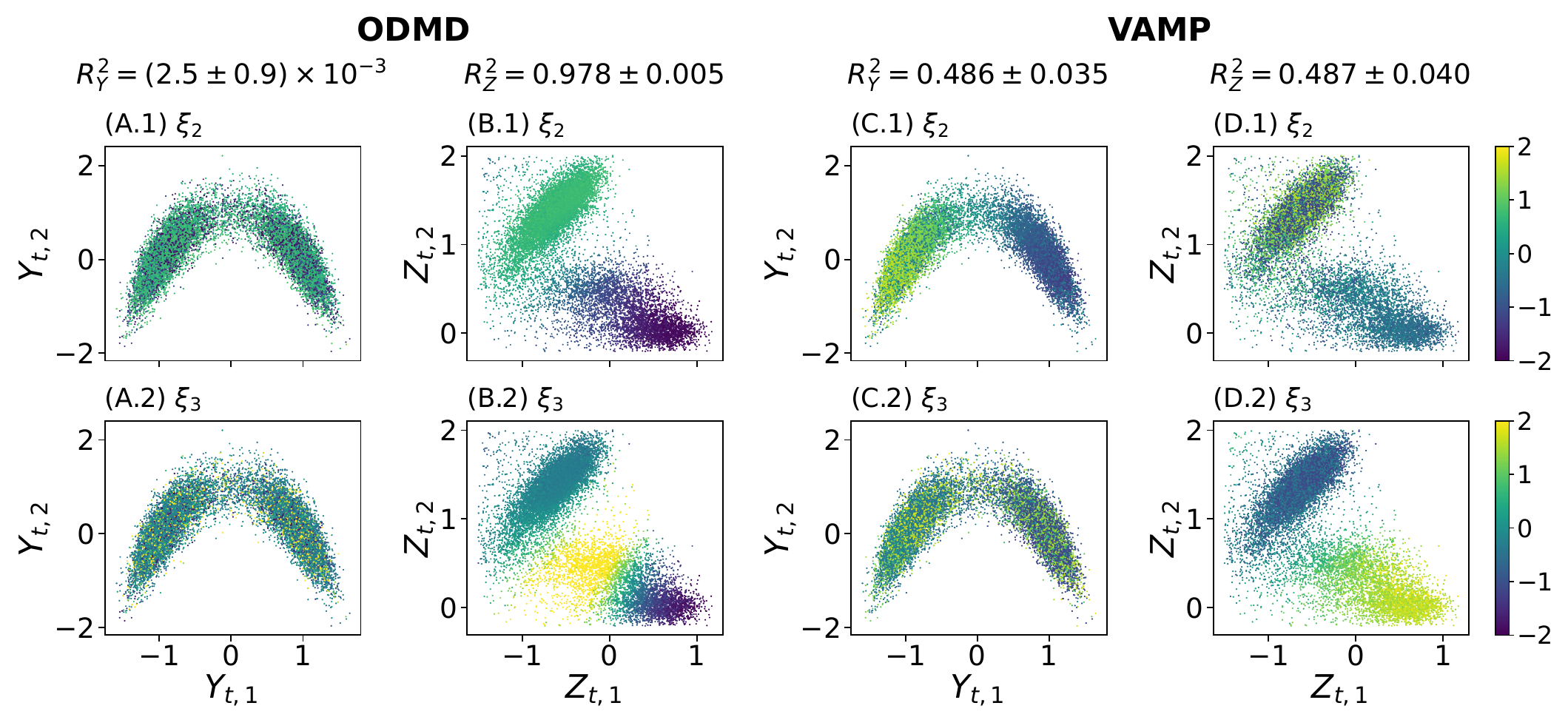}
\caption{Learned representations of the four-dimensional diffusion process obtained by ODMD and VAMP.
(A, B) The two nontrivial ODMD components $\xi_2$ and $\xi_3$.
(C, D) The two nontrivial dominant left singular functions
$\xi_2$ and $\xi_3$ obtained by VAMP.
Each point represents a sampled state projected onto the
$Y_t$ space (A, C) or the $Z_t$ space (B, D), with colors
indicating the values of $\xi_2$ or $\xi_3$.
The values $R_Y^2$ and $R_Z^2$, defined in
Eq.~\eqref{eq:subsystem-dependence}, quantify the fractions
of variance in $\xi(X_t)$ explained by $Y_t$ and $Z_t$ alone,
respectively, and are reported as mean $\pm$ standard deviation
over 10 independent experiments.}
    \label{fig:diffusion-xi}
\end{figure}

Fig.~\ref{fig:diffusion-xi} shows the two nontrivial ODMD components and the two nontrivial dominant left singular
functions obtained by VAMP, visualized in both the $Y_t$ and $Z_t$
spaces. To quantify the dependence of the learned representation
$\xi(X_t)$ on each subsystem, we define the fractions of
variance explained by $Y_t$ and $Z_t$ as
\begin{equation}
\begin{aligned}
R^2_Y
&=1-
\frac{
\mathbb{E}\!\left[
\left\|\xi(X_t)
-\mathbb{E}[\xi(X_t)\mid Y_t]\right\|^2
\right]
}{
\mathbb{E}\!\left[
\left\|\xi(X_t)-\mathbb{E}[\xi(X_t)]\right\|^2
\right]
},
\\
R^2_Z
&=1-
\frac{
\mathbb{E}\!\left[
\left\|\xi(X_t)
-\mathbb{E}[\xi(X_t)\mid Z_t]\right\|^2
\right]
}{
\mathbb{E}\!\left[
\left\|\xi(X_t)-\mathbb{E}[\xi(X_t)]\right\|^2
\right]
}.
\end{aligned}
\label{eq:subsystem-dependence}
\end{equation}
Values close to one or zero indicate that the corresponding
subsystem alone explains most or little of the variance in
$\xi(X_t)$, respectively. The detailed calculation procedure of $R_Y^2,R_Z^2$ is described in Appendix~\ref{app:estimation_subsystem_dependence}.
As shown in Fig.~\ref{fig:diffusion-xi}, both ODMD components
depend almost exclusively on $Z_t$, with $R_Y^2$ close to zero
and $R_Z^2$ close to one.
In contrast, the VAMP components $\xi_2$ and $\xi_3$ depend
primarily on $Y_t$ and $Z_t$, respectively, with both $R_Y^2$
and $R_Z^2$ approximately equal to $0.5$.
Both the visualizations and the quantitative results thus
demonstrate that ODMD selectively captures the observable-relevant
M\"uller process, whereas VAMP captures dynamical modes
associated with both subsystems.

\begin{figure}[tbp]
  \centering
  \includegraphics[width=0.9\linewidth]{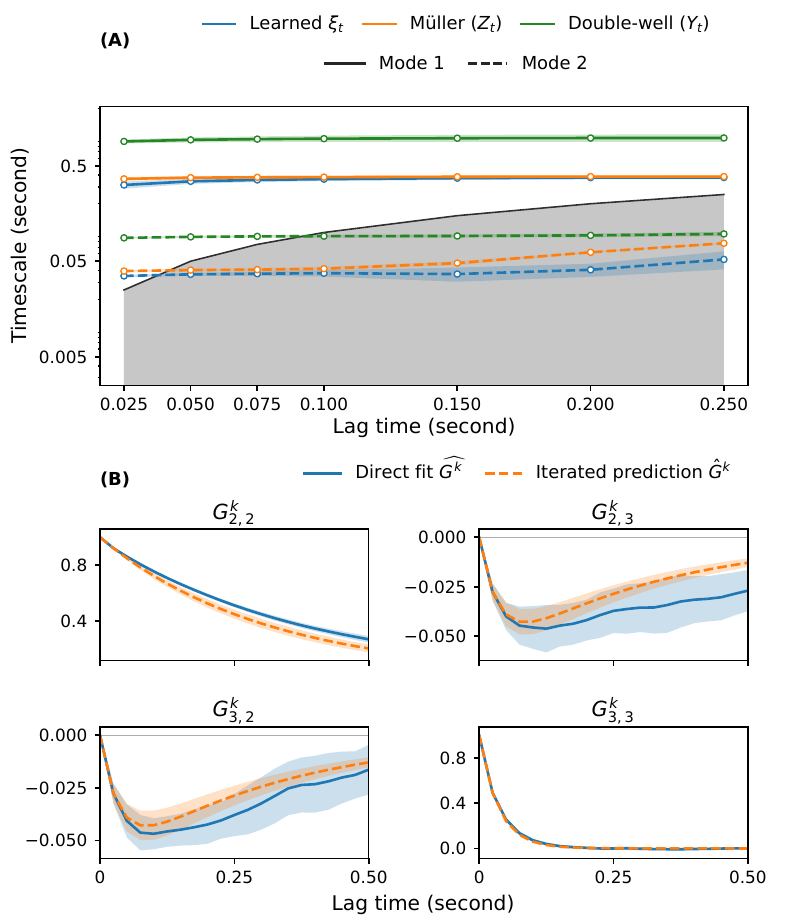}
  \caption{
Consistency tests of the reduced linear dynamics identified by ODMD for the four-dimensional diffusion process.
\textbf{(A)} Implied timescales of the learned ODMD representation
$\xi_t=\xi(X_t)$, the M\"uller process $Z_t$, and the double-well
process $Y_t$, where implied timescales of $\xi_t$ are calculated from $\widehat{G^k}$ (see Appendix~\ref{app:its}). Solid and dashed lines denote the first and second
nontrivial modes, respectively. The gray region indicates timescales
shorter than the lag time.
\textbf{(B)} Chapman--Kolmogorov test comparing the entries of
$\widehat{G^k}$ estimated directly at lag $k\tau$ (solid blue)
with those of $\hat G^k$ obtained by iterating the reduced linear model
estimated at $\tau=0.025\,\mathrm{s}$ (dashed orange).
Here, $G_{i,j}^k$ denotes the $(i,j)$-th entry of $\hat G^k$ or $\widehat{G^k}$.
The entry $G_{1,1}^k$ is omitted because $\xi_1=\gptthree{\mathds 1}$ and
hence $G_{1,1}^k=1$ for all $k$.
The entries $G_{1,j}^k$ and $G_{i,1}^k$ for $i,j>1$ are also
omitted, as they are approximately zero due to the zero-mean
property of the nontrivial components of $\xi$ and the approximate
stationarity of the sampled data.
The curves and shaded bands indicate the means and standard
deviations, respectively, over 10 independent runs.
}
  \label{fig:diffusion-xi-its-ck}
\end{figure}

To assess the consistency of the reduced linear dynamics identified by
ODMD, we estimate the matrices $\hat G$ and $\widehat{G^k}$ by
least-squares regression at lags $\tau$ and $k\tau$, respectively
(see Section~\ref{sec:prediction-with-representation}), such that
\[
\begin{aligned}
\mathbb{E}[\xi(X_{t+\tau})\mid\xi(X_t)]
&\approx \hat G^\top\xi(X_t),\\
\mathbb{E}[\xi(X_{t+k\tau})\mid\xi(X_t)]
&\approx \left(\widehat{G^k}\right)^\top\xi(X_t),
\qquad k>1.
\end{aligned}
\]
First, we examine the consistency of the implied timescales across
different lag times and compare them with those of the latent
M\"uller and double-well processes
(Fig.~\ref{fig:diffusion-xi-its-ck}(A)).
The implied timescales of $\xi$ are close to those of the M\"uller
process, indicating that the learned reduced dynamics capture the
dominant dynamical modes of the observable-relevant subsystem.
Second, we perform a Chapman--Kolmogorov test by comparing
the matrix elements of the directly estimated $\widehat{G^k}$
with those of the iterated prediction $\hat G^k$
(Fig.~\ref{fig:diffusion-xi-its-ck}(B)).
Together, these tests assess the consistency of the reduced linear
dynamics across multiple time horizons.

\begin{figure}[!tbp]
    \centering
    \includegraphics[width=0.93\linewidth]{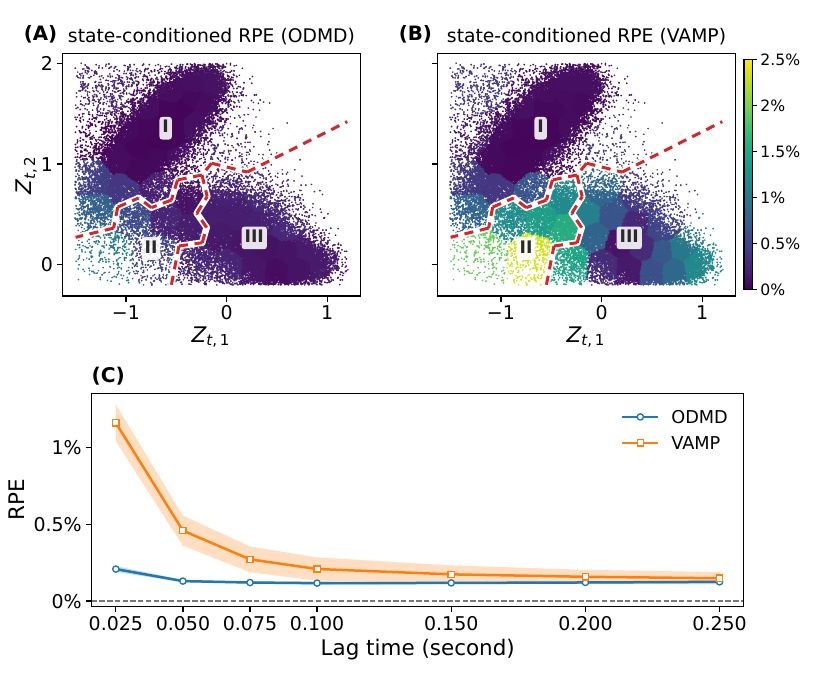}
    \caption{Prediction of the future observable in the
    four-dimensional diffusion process.
    (A, B) State-conditioned RPEs for ODMD and VAMP,
    respectively, averaged over 7 prediction horizons
    from $0.025$ to $0.250~\mathrm{s}$.
    The red dashed lines indicate the boundaries of the
    three metastable states (I, II, and III) identified
    by PCCA+.
    (C) Overall RPEs for ODMD and VAMP as functions of
    the prediction horizon $k\tau$.
    The solid lines indicate the means, and the shaded
    regions indicate one standard deviation above and
    below the means, over 10 independent experiments.}
    \label{fig:diffusion-regional-brier}
\end{figure}

We further evaluate the ability of the learned representations
to predict future distributions of the observable using the RPE defined in
\eqref{eq:relative-prediction-error}.
We partition the observed range of the observable into 20 intervals
$\mathbb O_1,\ldots,\mathbb O_{20}$ using $k$-means clustering and define
$\gamma_{\mathrm{test}}$ accordingly.
To examine how prediction accuracy depends on the initial
state, we partition the $Z_t$ space into 50 regions
$\mathbb X_1,\ldots,\mathbb X_{50}$ using $k$-means clustering and define the
state-conditioned RPE as
\begin{equation}
\label{eq:state-conditioned-rpe}
\mathrm{RPE}(k\tau\mid \mathbb X_i)
=
\max\left\{\frac{
\mathbb E_{\mathrm{data}}
\left[
\left\|
\gamma_{\mathrm{test}}(O_{t+k\tau})
-B^\top\xi(X_t)
\right\|^2
\mid Z_t\in \mathbb X_i
\right]
}{
\mathbb E_{\mathrm{data}}
\left[
\left\|
\gamma_{\mathrm{test}}(O_{t+k\tau})
-{B'}^\top\chi(X_t)
\right\|^2
\mid Z_t\in \mathbb X_i
\right]
}
-1,0\right\},
\end{equation}
The matrices $B$ and $B'$ are fitted by least squares using
all valid training pairs in the trajectory at the given horizon,
as in \eqref{eq:relative-prediction-error}. The conditional averages
are then computed over the subset of these pairs with
$Z_t\in\mathbb X_i$.
Since the predictors are fitted globally rather than within
each region, the relative prediction error within a region
may be negative and is therefore truncated at zero.
Figs.~\ref{fig:diffusion-regional-brier}(A,B) show the
state-conditioned RPEs for ODMD and VAMP, averaged over
7 prediction horizons \gptthree{$k\tau$ with
$k\in\{1,2,3,4,6,8,10\}$ and $\tau=0.025~\mathrm{s}$}.
The red dashed lines indicate the boundaries of the three
metastable states (I, II, and III) identified by applying
PCCA+ to an MSM constructed with 50 microstates obtained
by $k$-means clustering of $Z_t$ and a lag time of
0.05~$\mathrm{s}$.
ODMD achieves lower state-conditioned RPEs than VAMP in
most regions, with the largest differences observed in
metastable state II.
As shown in Fig.~\ref{fig:diffusion-xi}, the VAMP representation
does not effectively distinguish metastable states II and III,
whereas the ODMD component $\xi_3$ can separate them.
This may explain why the high state-conditioned RPEs of VAMP are concentrated
primarily in metastable state II.
Fig.~\ref{fig:diffusion-regional-brier}(C) further shows that
ODMD consistently achieves lower overall RPEs than VAMP
across all tested prediction horizons. More details of the prediction experiments are provided in Appendix~\ref{app:qoi-prediction-experiments}.

Moreover, we examine the sensitivity of ODMD to the reduced
dimension $m$ using this example, with the results presented
in Appendix~\ref{app:dimension_sensitivity}.

\subsection{Diffusion process with nonlinear mixed observations}
\label{sec:diffusion-2}

We now consider the same latent diffusion processes $Y_t$
and $Z_t$ and the same observable as in Section~\ref{sec:diffusion-1},
but increase the state dimension from four to eight and
introduce nonlinear mixing between the coordinates
of the two subsystems.
Specifically, let $S_t=(Y_t,Z_t)\in\mathbb R^4$ and construct
an eight-dimensional state $X_t=F(S_t)\in\mathbb R^8$.
We first standardize the latent coordinates as
\[
    \widetilde{S}_t = D^{-1}(S_t-\mu),
\]
where $\mu$ is the empirical mean vector and $D$ is the diagonal
matrix of componentwise empirical standard deviations, both
computed from the training trajectory. We then define
\[
    u_t =
    \tanh\left(
        \frac{1}{2}Q\widetilde{S}_t
    \right),
\]
where $Q\in\mathbb R^{4\times4}$ is a fixed orthogonal mixing
matrix and $\tanh$ acts componentwise.
For $j=1,\ldots,4$, let
\[
    r_{t,j}=2+\frac{1}{2}u_{t,j},
    \qquad
    \theta_{t,j}=2u_{t,j+1}+\frac{1}{2}u_{t,j},
\]
with $u_{t,5}=u_{t,1}$.
The observed coordinates are constructed as
\begin{equation}
    X_{t,2j-1}=r_{t,j}\cos\theta_{t,j},
    \qquad
    X_{t,2j}=r_{t,j}\sin\theta_{t,j},
    \qquad j=1,\ldots,4.
    \label{eq:nonlinear_observation}
\end{equation}
Under this transformation, the separation of the two latent
subsystems is no longer explicit in the observed state space.
Nevertheless, the map $F$ is injective and thus preserves
all information about the latent state.
Further details are provided in Appendix~\ref{app:nonlinear-obs}.

\begin{figure}[!tbp]
    \centering
    \includegraphics[width=0.9\linewidth]{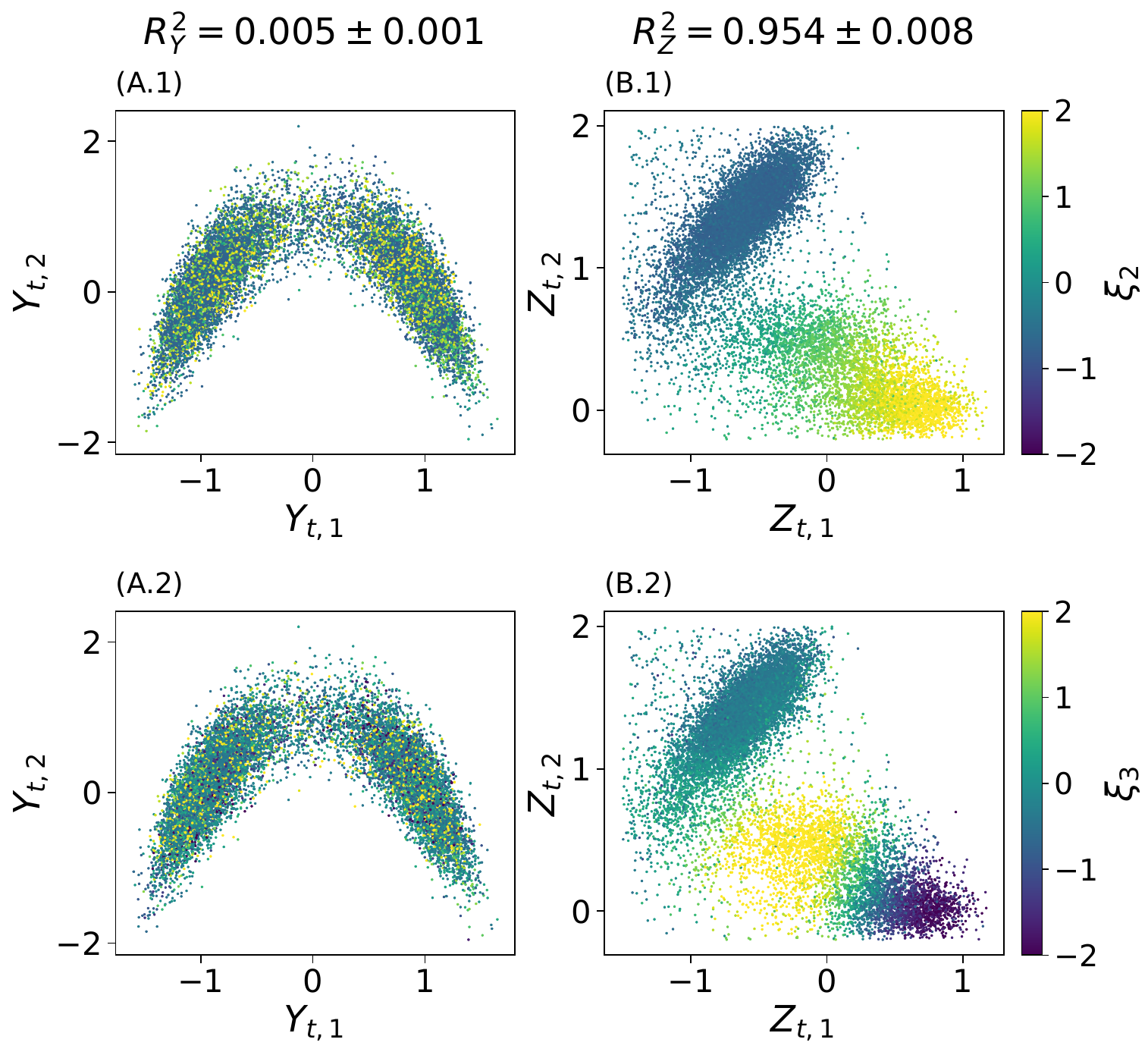}
    \caption{Representation learned by ODMD for the eight-dimensional diffusion process.
    (A, B) The two nontrivial components $\xi_2$ (top row)
    and $\xi_3$ (bottom row) visualized in the latent
    subsystem coordinates $Y_t$ and $Z_t$, respectively.
    The values $R_Y^2$ and $R_Z^2$ quantify the fractions
    of the total variance in $\xi(X_t)$ explained by
    $Y_t$ alone and $Z_t$ alone, respectively, and are reported as mean $\pm$ standard deviation over 10 independent experiments.}
    \label{fig:nonlinear-xi}
\end{figure}

\begin{figure}[!tbp]
    \centering
    \includegraphics[width=0.8\linewidth]{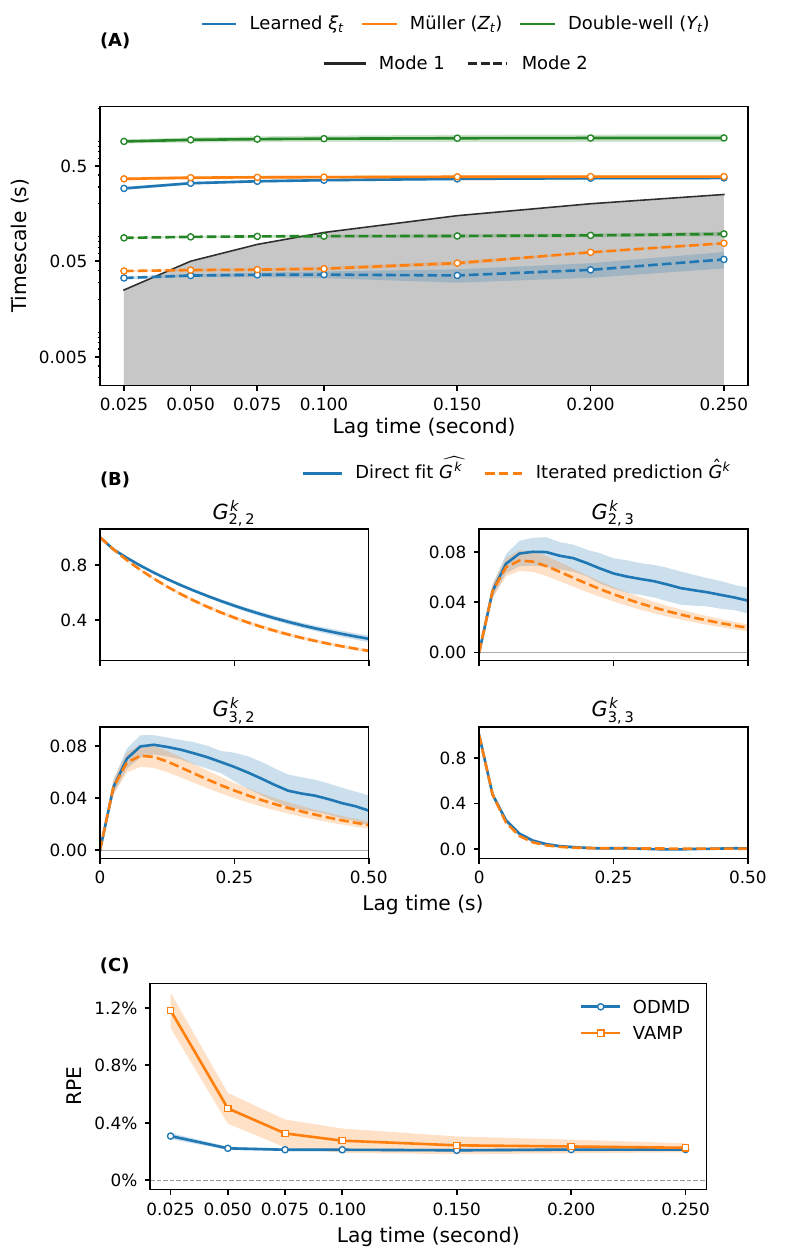}
    \caption{Dynamical consistency and predictive performance for the eight-dimensional diffusion process.
    (A) Implied timescales of the learned representation
    $\xi_t$ and the latent processes $Y_t$ and $Z_t$.
    Solid and dashed lines represent the first and second
    nontrivial modes, respectively.
    (B) Entrywise comparison of the propagator
    $\widehat{G^k}$ estimated directly at lag $k\tau$
    and the iterated prediction $\hat G^k$.
    (C) RPEs for ODMD and VAMP as functions of the
    prediction horizon $k\tau$.
    Shaded bands around the curves indicate one standard
    deviation above and below the means over 10
    independent experiments.}
    \label{fig:nonlinear-xi-its}
\end{figure}

Despite the increased state dimension and nonlinear mixing,
ODMD with $m=3$ identifies a representation similar to that
obtained from the original coordinates in
Section~\ref{sec:diffusion-1}.
As shown in Fig.~\ref{fig:nonlinear-xi}, the learned components
$\xi_2$ and $\xi_3$ exhibit similar spatial structures to
their counterparts in Fig.~\ref{fig:diffusion-xi}, depending
predominantly on the observable-relevant M\"uller process $Z_t$.
This is further supported by
$R_Y^2, R_Z^2$.
The learned representation also retains good consistency
with linear reduced dynamics, as evidenced by the implied
timescales close to those of the M\"uller process
(Fig.~\ref{fig:nonlinear-xi-its}(A)) and the reasonable
agreement between the directly estimated and iterated
propagators, despite some discrepancies at longer lag times
(Fig.~\ref{fig:nonlinear-xi-its}(B)).
Furthermore, ODMD maintains low RPEs and
consistently outperforms VAMP across all tested prediction
horizons (Fig.~\ref{fig:nonlinear-xi-its}(C)).
These results show that ODMD can still identify similar
observable-relevant representations while largely preserving
their linear dynamical consistency and predictive accuracy
under higher-dimensional, nonlinearly mixed observations.

\section{Conclusion}\label{sec:conclusion}

In this work, we developed an operator-theoretic framework for observable-oriented model reduction of stochastic dynamics. We introduced an observable-augmented Koopman operator and defined observable-oriented invariant subspaces based on this operator. We established sufficient conditions for dynamic closure and future observable predictability, together with quantitative error bounds under approximate invariance.

Based on this framework, we developed ODMD, a data-driven method that approximates the augmented Koopman operator and identifies observable-oriented invariant subspaces through optimization. Numerical experiments demonstrate that ODMD effectively captures observable-relevant dynamical processes while suppressing observable-irrelevant dynamics, even under nonlinear observations.

These results suggest a route toward constructing reduced models that focus on prescribed observables rather than the dominant dynamics of the full system. Future work may explore neural-network-based feature learning and applications to molecular dynamics and other complex stochastic systems.

\bmhead{Acknowledgements}

H.W. acknowledges support from the National Natural Science Foundation of China (Grant No. 12171367). F.N. acknowledges support from the Deutsche Forschungsgemeinschaft (DFG, German Research Foundation) through SFB 1114 (Project No. 235221301, Projects A04 and B08), and from the Berlin Mathematics Research Center MATH+ (Project AA1-10).


\bibliography{citations}

\begin{appendices}
\renewcommand*{\theHfigure}{appendix.\Alph{section}.\arabic{figure}}

\section{Definition of $\rho_O$ and $\rho_X$}\label{app:distribution}

We first consider the case where the simulation data consist of $S$ independent trajectories $\{(X_t^1,O_t^1)\}_{t=0}^T,\ldots,\{(X_t^S,O_t^S)\}_{t=0}^T$ of length $T$ and initial states $X_0^1,\ldots,X_0^S$ are identically and independently distributed. $\rho_O,\rho_X$ are then defined as $\rho_O=\frac{1}{T-\tau+1}\sum_{t=\tau}^T \int_\mathbb X p_t(o,x)\mathrm dx$ and $\rho_X=\frac{1}{T-\tau+1}\sum_{t=0}^{T-\tau} \int_\mathbb O p_t(o,x)\mathrm do$, where $p_t(o,x)$ denotes the joint probability density of $(O_t^s,X_t^s)$ for all $s$.

In more general cases where trajectories $\{(X_t^1,O_t^1)\}_{t=0}^{T_1},\ldots,\{(X_t^S,O_t^S)\}_{t=0}^{T_S}$ are generated with different initial conditions and different lengths, $\rho_O,\rho_X$ are defined as averages of marginal distributions of $\{O_t^s|t\in[\tau,T_s],s\in[1,S]\}$ and $\{X_t^s|t\in[0,T_s-\tau],s\in[1,S]\}$.

\section{Sufficient conditions for $\|\mathcal K_O^\tau\|_{\mathrm{HS}}<\infty$}
\label{app:hs-condition}

Assume that there exists a function
$\kappa_\tau:\mathbb X\times\mathbb O\times\mathbb X\to\mathbb R_+$
such that
\[
\mathbb P(O_{t+\tau}\in\mathbb A,X_{t+\tau}\in\mathbb B
\mid X_t=x')
=
\int_{\mathbb A}\int_{\mathbb B}
\kappa_\tau(x',o,x)\,\mathrm dx\,\mathrm do
\]
for any measurable sets $\mathbb A\subseteq\mathbb O$
and $\mathbb B\subseteq\mathbb X$.
Suppose further that there exists a constant $M>0$ such that
\[
\kappa_\tau(x',o,x)\leq M\rho_O(o)\rho_X(x)
\]
for all $o\in\mathbb O$ and $x,x'\in\mathbb X$.

Under these assumptions, $\mathcal K_O^\tau$ is an HS operator,
since
\begin{eqnarray*}
\|\mathcal K_O^\tau\|_{\mathrm{HS}}^2
&=&
\iiint
\frac{\kappa_\tau(x',o,x)^2}
{\rho_O(o)\rho_X(x)}
\rho_X(x')\,\mathrm do\,\mathrm dx\,\mathrm dx'\\
&\leq&
M\iiint
\kappa_\tau(x',o,x)\rho_X(x')
\,\mathrm do\,\mathrm dx\,\mathrm dx'\\
&=&
M\int \rho_X(x')\,\mathrm dx'\\
&=&M<\infty.
\end{eqnarray*}

Another sufficient condition is that $\mathbb O$ is a finite set
and the Koopman operator $\mathcal K^\tau$ associated with
$X_t$ is an HS operator.
In this case, $\rho_O(o)$ denotes the probability mass of $o$,
and we assume without loss of generality that
$\rho_O(o)>0$ for all $o\in\mathbb O$.
Let $\kappa_{X,\tau}(x',x)$ denote the transition density of $X_t$, and define
\[
\kappa_{\tau}(x',o,x)=\kappa_{X,\tau}(x',x)\mathbb{P}(O_{t}=o|X_{t}=x).
\]
We have
\begin{eqnarray*}
\|\mathcal K_O^\tau\|_{\mathrm{HS}}^2
&=&
\sum_{o\in\mathbb O}\iint
\frac{\kappa_\tau(x',o,x)^2}
{\rho_O(o)\rho_X(x)}
\rho_X(x')\,\mathrm dx\,\mathrm dx'\\
&\leq&
\frac{1}{\min_{o\in\mathbb O}\rho_O(o)}
\iint
\frac{\kappa_{X,\tau}(x',x)^2}{\rho_X(x)}
\rho_X(x')\,\mathrm dx\,\mathrm dx'\\
&=&
\frac{\|\mathcal K^\tau\|_{\mathrm{HS}}^2}
{\min_{o\in\mathbb O}\rho_O(o)}
<\infty.
\end{eqnarray*}

\section{Proof of Theorem \ref{thm:otica-properties}}\label{app:proof-thm}

\subsection{Proof of \eqref{eq:thm-closure}}\label{proof-thm-closure}
Let $\gptthree{g(o)\equiv 1}$ and define the residual operator
\begin{equation}
\mathcal{R} = \mathcal{K}_O^\tau \mathcal{U}_{O,\xi} - \mathcal{U}_\xi \mathcal{K}_O^\tau \mathcal{U}_{O,\xi}. \label{eq:residual-operator}
\end{equation}
For each $i = 1, \dots, m$, since $g(*) \xi_i(\cdot) \in \mathrm{span}\{\xi_1, \dots, \xi_m\}$ for every fixed $o \in \mathbb{O}$, we have $\mathcal{U}_{O,\xi}(g(*) \xi_i(\cdot)) = g(*) \xi_i(\cdot)$. Consequently,
\begin{align*}
\mathbb{E}[\xi_i(X_{t+\tau}) \mid X_t = x] &= \mathbb{E}[g(O_{t+\tau})\xi_i(X_{t+\tau}) \mid X_t = x] \\
&= \mathcal{K}_O^\tau (g(*) \xi_i(\cdot))(x) \\
&= \mathcal{K}_O^\tau \mathcal{U}_{O,\xi} (g(*) \xi_i(\cdot))(x) \\
&= \mathcal{U}_\xi \mathcal{K}_O^\tau \mathcal{U}_{O,\xi} (g(*) \xi_i(\cdot))(x) + \mathcal{R}(g(*) \xi_i(\cdot))(x).
\end{align*}
Since $\mathcal{U}_\xi \mathcal{K}_O^\tau \mathcal{U}_{O,\xi}(g(*) \xi_i(\cdot)) \in \mathbb{U}_\xi$, there exists a matrix $G = [G_{ji}] \in \mathbb{R}^{m \times m}$ such that
\[
\mathcal{U}_\xi \mathcal{K}_O^\tau \mathcal{U}_{O,\xi}(g(*) \xi_i(\cdot)) = \sum_{j=1}^m G_{ji} \xi_j, \qquad i = 1, \dots, m.
\]
In vector form, this gives
\[
\mathbb{E}[\xi(X_{t+\tau}) \mid X_t = x] - G^\top \xi(x) = \begin{pmatrix} \mathcal{R}(g(*) \xi_1(\cdot))(x) \\ \vdots \\ \mathcal{R}(g(*) \xi_m(\cdot))(x) \end{pmatrix}.
\]
Taking the Euclidean norm in $\mathbb{R}^m$ and integrating with respect to $\rho_X$, we obtain
\begin{align*}
\|r_c\|_{\rho_X}^2 &= \sum_{i=1}^m \|\mathcal{R}(g(*) \xi_i(\cdot))\|_{\rho_X}^2 \\
&\le \sum_{i=1}^m \|\mathcal{R}\|^2 \|g(*) \xi_i(\cdot)\|_{\rho_O \otimes \rho_X}^2 \\
&\le \|\mathcal{R}\|_{\mathrm{HS}}^2 \sum_{i=1}^m \|\xi_i\|_{\rho_X}^2 \\
&\le \epsilon^2 \mathbb{E}_{\rho_X}[\|\xi(X)\|^2],
\end{align*}
where we used $\|g\|_{\rho_O} = 1$ and $\|\mathcal{R}\| \le \|\mathcal{R}\|_{\mathrm{HS}} \le \epsilon$. Note that this argument holds even if the components of $\xi$ are linearly dependent. Moreover, when $\xi_1, \dots, \xi_m$ are orthonormal in $\mathcal{L}^2(\mathbb{X}, \rho_X)$, the functions $\{g(*) \xi_i(\cdot)\}_{i=1}^m$ are orthonormal in $\mathcal{L}^2(\mathbb{O} \times \mathbb{X}, \rho_O \otimes \rho_X)$, and the stronger bound $\|r_c\|_{\rho_X}^2 \le \|\mathcal{R}\|_{\mathrm{HS}}^2 \le \epsilon^2$ follows directly from the definition of the HS norm.

\subsection{Proof of \eqref{eq:thm-pred}}
Before proceeding with the proof, we introduce some notation and definitions. We denote $(o_1,\ldots,o_r)$ by $o_{1:r}$. For a given $h\in \mathcal L^2(\mathbb O^s,\rho_O^{\otimes s})$, we define
\[
f_r(o_{1:r},x)=
\begin{cases}
\mathbb E\!\left[h(o_{1:r},O_{t+(r+1)\tau},\ldots,O_{t+s\tau})\mid X_{t+r\tau}=x\right], & 1\le r<s\\[6pt]
h(o_{1:s})\gptthree{\mathds 1}(x), & r=s
\end{cases}
\]

We also define
\[
f_0(x)=
\mathbb{E}\left[
h(O_{t+\tau},\ldots,O_{t+s\tau})
\mid X_t=x
\right].
\]

For $r=1,\ldots,s$, define the operator
$\mathcal F_r$ by

\[
\mathcal F_r f(o_{1:r-1},x)=\mathbb E\!\left[f(o_{1:r-1},O_{t+r\tau},X_{t+r\tau})\mid X_{t+(r-1)\tau}=x\right],
\]
for $f:\mathbb O^r\times\mathbb X\to\mathbb R$.
By construction, $\mathcal F_r=\mathcal I_{r-1}\otimes\mathcal K_O^\tau$, where $\mathcal I_{r-1}$ denotes the identity operator on $\mathcal L^2(\mathbb O^{r-1},\rho_O^{\otimes(r-1)})$. Hence, by the multiplicative property of the operator norm on tensor products of Hilbert spaces,
\[
\|\mathcal F_r\|=\|\mathcal K_O^\tau\|\le\|\mathcal K_O^\tau\|_{\mathrm{HS}}.
\]

For $r=0,\ldots,s$, let
\[
\mathcal H_r
=
\mathcal L^2(\mathcal O^r\times\mathcal X,
\rho_O^{\otimes r}\otimes\rho_X).
\]
We define the projection
\[
\Pi_r=I_r\otimes U_\xi
\]
on $\mathcal H_r$, where $I_r$ is the
identity operator on
$\mathcal L^2(\mathbb O^r,\rho_O^{\otimes r})$.
In particular, $\Pi_0=U_\xi$ and
$\Pi_1=U_{O,\xi}$.

We define $\tilde f_r$ recursively by
\[
\tilde f_s=f_s,
\qquad
\tilde f_{r-1}
=
\Pi_{r-1}\mathcal F_r\tilde f_r,
\quad r=s,s-1,\ldots,1.
\]

We now proceed to prove \eqref{eq:thm-pred}.

\paragraph{Part 1.} 
We first show that $f_r,\tilde f_r\in\mathcal H_r$
for $r=0,\ldots,s$, and derive an
upper bound on
$\|\tilde f_r\|_{\mathcal H_r}$.
 \gptthree{By conditioning on $(O_{t+r\tau},X_{t+r\tau})$ and
using the Markov property in the problem setting,}
\begin{align*}
f_{r-1}(o_{1:r-1},x) &= \mathbb E\!\left[h(o_{1:r-1},O_{t+r\tau},\ldots,O_{t+s\tau})\mid X_{t+(r-1)\tau}=x\right] \\
&= \mathbb E\!\left[\mathbb E\!\left[h(o_{1:r-1},O_{t+r\tau},\ldots,O_{t+s\tau})\mid \gptthree{O_{t+r\tau},\,X_{t+r\tau}}\right]\mid X_{t+(r-1)\tau}=x\right] \\
&= \mathbb E\!\left[f_r(o_{1:r-1},O_{t+r\tau},X_{t+r\tau})\mid X_{t+(r-1)\tau}=x\right] \\
&= \mathcal F_r f_r(o_{1:r-1},x).
\end{align*}
Hence, if $f_r\in\mathcal L^2(\mathbb O^r\times\mathbb X,\rho_O^{\otimes r}\otimes\rho_X)$, then
\[
\|f_{r-1}\|_{\rho_O^{\otimes(r-1)}\otimes\rho_X} \le \|\mathcal F_r\| \|f_r\|_{\rho_O^{\otimes r}\otimes\rho_X} = \|\mathcal K_O^\tau\| \|f_r\|_{\rho_O^{\otimes r}\otimes\rho_X}.
\]

Likewise, by the recursive definition of
$\tilde f_r$ and the contractivity
of $\Pi_{r-1}$, we obtain
\[
\begin{aligned}
\|\tilde f_{r-1}\|_{\mathcal H_{r-1}}
&=
\|\Pi_{r-1}\mathcal F_r\tilde f_r\|
_{\mathcal H_{r-1}}\\
&\leq
\|\mathcal F_r\tilde f_r\|_{\mathcal H_{r-1}}\\
&\leq
\|\mathcal K_O^\tau\|
\|\tilde f_r\|_{\mathcal H_r}.
\end{aligned}
\]

Combining these estimates with
$f_s=\tilde f_s=h$, we obtain
$f_r,\tilde f_r\in\mathcal H_r$
and
\[
\|\tilde f_r\|_{\mathcal H_r}
\leq
\|\mathcal K_O^\tau\|^{s-r}
\|h\|_{\rho_O^{\otimes s}},
\qquad r=0,\ldots,s.
\]

\paragraph{Part 2.} 
We now estimate the operator norm of
\[
\mathcal F_r\Pi_r-\Pi_{r-1}\mathcal F_r\Pi_r,
\]
regarded as an operator from
$\mathcal H_r$ to $\mathcal H_{r-1}$.

Consider a function of the form
\[
f(o_{1:r},x)
=g_1(o_{1:r-1})g_2(o_r,x),
\]
where
$g_1\in \mathcal L^2(\mathbb O^{r-1},
\rho_O^{\otimes(r-1)})$
and
$g_2\in \mathcal L^2(\mathbb O\times\mathbb X,
\rho_O\otimes\rho_X)$.

By the definitions of $\Pi_r$ and $\mathcal F_r$,
we have
\[
\mathcal F_r\Pi_r f
=
g_1\,\mathcal K_O^\tau U_{O,\xi}g_2,
\]
and
\[
\Pi_{r-1}\mathcal F_r\Pi_r f
=
g_1\,U_\xi\mathcal K_O^\tau
U_{O,\xi}g_2.
\]

Combining the above equations yields
\[
(\mathcal F_r\Pi_r-\Pi_{r-1}\mathcal F_r\Pi_r)f
=
g_1\,\mathcal Rg_2,
\]
where $\mathcal R$ is defined in Appendix~\ref{proof-thm-closure}.

By linearity, density of finite sums of
product functions, and boundedness,
we obtain
\[
\mathcal F_r\Pi_r-\Pi_{r-1}\mathcal F_r\Pi_r
=
I_{r-1}\otimes \mathcal R.
\]

Consequently,
\[
\|\mathcal F_r\Pi_r-\Pi_{r-1}\mathcal F_r\Pi_r\|
=
\|\mathcal R\|
\leq\epsilon.
\]

\paragraph{Part 3.} We now prove \eqref{eq:thm-pred}. Since
$\Pi_r\tilde f_r=\tilde f_r$
for $r=0,\ldots,s$, we have
\[
\begin{aligned}
f_{r-1}-\tilde f_{r-1}
&=
\mathcal F_rf_r-\Pi_{r-1}\mathcal F_r\tilde f_r\\
&=
\mathcal F_r(f_r-\tilde f_r)\\
&\quad+
(\mathcal F_r\Pi_r-\Pi_{r-1}\mathcal F_r\Pi_r)
\tilde f_r.
\end{aligned}
\]

Taking norms and using the results of Parts 1 and 2 gives
\[
\begin{aligned}
&\|f_{r-1}-\tilde f_{r-1}\|
_{\mathcal H_{r-1}}\\
&\leq
\|\mathcal K_O^\tau\|
\|f_r-\tilde f_r\|_{\mathcal H_r} +
\epsilon\|\tilde f_r\|_{\mathcal H_r}\\
&\leq
\|\mathcal K_O^\tau\|
\|f_r-\tilde f_r\|_{\mathcal H_r} +
\epsilon\|\mathcal K_O^\tau\|^{s-r}
\|h\|_{\rho_O^{\otimes s}}.
\end{aligned}
\]

Iterating this inequality from $r=s$
to $r=1$, and using
$f_s=\tilde f_s$, yields
\[
\|f_0-\tilde f_0\|_{\rho_X}
\leq
s\epsilon
\|\mathcal K_O^\tau\|^{s-1}
\|h\|_{\rho_O^{\otimes s}}.
\]

Since
$\|\mathcal K_O^\tau\|
\leq
\|\mathcal K_O^\tau\|_{\mathrm{HS}}$,
we obtain
\[
\|f_0-\tilde f_0\|_{\rho_X}
\leq
s\epsilon
\|\mathcal K_O^\tau\|_{\mathrm{HS}}^{s-1}
\|h\|_{\rho_O^{\otimes s}}.
\]

Finally, since
$\tilde f_0\in\mathbb U_\xi$,
there exists $b\in\mathbb R^m$
such that $\widetilde f_0=b^\top\xi$.
Thus, $r_p=f_0-\widetilde f_0$
satisfies \eqref{eq:thm-pred}.

\section{Analysis of Example~\ref{exa:independent-Markov}}
\label{app:independent-Markov}

According to Theorem~1 of \cite{Wu_Noé_JNS_2020}, we have
$\gptthree{\mathds 1}\in\mathbb U_\xi$. Therefore, it remains to show that
\eqref{eq:ideal-projection} is satisfied with
$\epsilon=0$ for this example.

According to Appendix~A.3 of \cite{Wu_Noé_JNS_2020}, since
$\tilde{\mathcal K}^{\tau}$ has exactly $m$ non-zero singular values,
its transition density admits the representation
\[
\tilde p_\tau(z,z')
=
\psi(z)^\top S\phi(z')\tilde\rho(z'),
\]
where $S$ is the diagonal matrix containing the nonzero singular
values, and $\phi(z)\in\mathbb R^m$ collect
the corresponding right singular functions, and $\tilde\rho$ is a
reference density.

For any
$f\in\mathcal L^2(\mathbb O\times\mathbb X,
\rho_O\otimes\rho_X)$, there exists a function $c:\mathbb O\to\mathbb R^m$ such that
\[
\mathcal U_{O,\xi} f(o,x)
=
c(o)^\top\psi(z)
\]
for $x=(y,z)$. Therefore,
\begin{eqnarray*}
\mathcal K_O^\tau\mathcal U_{O,\xi} f(y,z)
&=&
\mathbb E\left[
c(O_{t+\tau})^\top\psi(Z_{t+\tau})
\mid X_t=(y,z)
\right]
\\
&=&
\mathbb E\left[
c(O_{t+\tau})^\top\psi(Z_{t+\tau})
\mid Z_t=z
\right]
\\
&=&
\iint
\tilde p_\tau(z,z')
\tilde q(z',o')
c(o')^\top\psi(z')
\,\mathrm{d}z'\,\mathrm{d}o'
\\
&=&
\iint
\psi(z)^\top S\phi(z')\tilde\rho(z')
\tilde q(z',o')
c(o')^\top\psi(z')
\,\mathrm{d}z'\,\mathrm{d}o'
\\
&=&
\psi(z)^\top S
\iint
\phi(z')\tilde\rho(z')
\tilde q(z',o')
c(o')^\top\psi(z')
\,\mathrm{d}z'\,\mathrm{d}o',
\end{eqnarray*}
which implies that $\mathcal K_O^\tau\mathcal U_{O,\xi} f$ is a linear combination
of the components of $\psi(z)$ and therefore belongs to
$\mathbb U_\xi$. Since this equation holds for every
$f\in\mathcal L^2(\mathbb O\times\mathbb X,
\rho_O\otimes\rho_X)$, we obtain
\[
\mathcal U_\xi\mathcal K_O^\tau\mathcal U_{O,\xi} f
=
\mathcal K_O^\tau\mathcal U_{O,\xi} f,
\]
and consequently,
\[
\left\Vert\mathcal U_\xi\mathcal K_O^\tau\mathcal U_{O,\xi}
-
\mathcal K_O^\tau\mathcal U_{O,\xi}\right\Vert_\mathrm{HS}=0.
\]

\section{Analysis of the approximation of $\mathcal K_O^\tau$}\label{app:Galerkin}
We assume that
$\mathbb E[\|\gamma(O_{t+\tau})\otimes
\chi(X_{t+\tau})\|^2]<\infty$, and the dictionary functions satisfy the
exact orthonormality conditions in \eqref{eq:basis-constraint}. Statistical errors arising from finite-sample estimation
are not considered here.

Under above assumptions, the loss function in \eqref{eq:least-squares-K} can be expanded as
\begin{eqnarray*}
\mathbb{E}\left[\left\Vert \gamma(O_{t+\tau})\otimes\chi(X_{t+\tau})-K^{\top}\chi(X_{t})\right\Vert ^{2}\right] & = & \mathbb{E}\left[\mathrm{tr}\left(K^{\top}\chi(X_{t})\chi(X_{t})^{\top}K\right)\right]\\
 &  & -2\mathbb{E}\left[\mathrm{tr}\left(K^{\top}\chi(X_{t})\left(\gamma(O_{t+\tau})\otimes\chi(X_{t+\tau})\right)^{\top}\right)\right]\\
 &  & +\mathbb{E}\left[\left\Vert \gamma(O_{t+\tau})\otimes\chi(X_{t+\tau})\right\Vert ^{2}\right]\\
 & = & \mathrm{tr}\left(K^{\top}\mathbb{E}\left[\chi(X_{t})\chi(X_{t})^{\top}\right]K\right)\\
 &  & -2\mathrm{tr}\left(K^{\top}\mathbb{E}\left[\chi(X_{t})\left(\gamma(O_{t+\tau})\otimes\chi(X_{t+\tau})\right)^{\top}\right]\right)\\
 &  & +\mathbb{E}\left[\left\Vert \gamma(O_{t+\tau})\otimes\chi(X_{t+\tau})\right\Vert ^{2}\right]\\
 & = & \sum_{i}\left[\mathrm{tr}\left(K_{i}^{\top}BK_{i}\right)-2\mathrm{tr}\left(K_{i}^{\top}A_{i}^{\top}\right)\right]\\
 &  & +\mathbb{E}\left[\left\Vert \gamma(O_{t+\tau})\otimes\chi(X_{t+\tau})\right\Vert ^{2}\right]
\end{eqnarray*}
where
\begin{eqnarray*}
\left[A_{i}\right]_{jk} & = & \mathbb{E}\left[\gamma_{i}(O_{t+\tau})\chi_{j}(X_{t+\tau})\chi_{k}(X_{t})\right]\\
 & = & \left\langle \mathcal{K}_{O}^{\tau}\left(\gamma_{i}(*)\chi_{j}(\cdot)\right),\chi_{k}\right\rangle _{\rho_{X}},\quad i=1,\ldots,m_{O},\\
\left[B\right]_{jk} & = & \mathbb{E}\left[\chi_{j}(X_{t})\chi_{k}(X_{t})\right]\\
 & = & \left\langle \chi_{j},\chi_{k}\right\rangle _{\rho_{X}}.
\end{eqnarray*}
By setting the gradient of the loss function with respect to $K_i$
to zero, the optimal coefficient matrices are obtained as
\[
K_i=B^{-1}A_i^\top,
\qquad i=1,\ldots,m_O.
\]
Specifically, if \eqref{eq:basis-constraint} holds, we have $B=I$ and
\[
K_i=A_i^\top=\mathbb E\left[\chi(X_t)\gamma_i(O_{t+\tau})\chi(X_{t+\tau})^\top\right].
\]

For
\[
f(o,x)
=
\sum_{i=1}^{m_O}\sum_{j=1}^{m_X}
c_{ij}\gamma_i(o)\chi_j(x),
\]
the resulting finite-dimensional approximation of
$\mathcal K_O^\tau$ is then given by
\begin{equation}\label{eq:hat-K}
\widehat{\mathcal K}_O^\tau f(x)
=
\sum_{i=1}^{m_O}
(c_{i1},c_{i2},\ldots,c_{im_X})
K_i^\top\chi(x).
\end{equation}

We next verify that the resulting approximation satisfies the
Galerkin orthogonality condition.
Let
$c_i=(c_{i1},\ldots,c_{im_X})^\top$. Then, for each
$k=1,\ldots,m_X$,
\begin{eqnarray*}
\left\langle
\widehat{\mathcal K}_O^\tau f,
\chi_k
\right\rangle_{\rho_X}
&=&
\sum_{i=1}^{m_O}
\left\langle
c_i^\top K_i^\top\chi(\cdot),
\chi_k(\cdot)
\right\rangle_{\rho_X}
\\
&=&
\sum_{i=1}^{m_O}
c_i^\top K_i^\top
\left\langle
\chi(\cdot),\chi_k(\cdot)
\right\rangle_{\rho_X}
\\
&=&
\sum_{i=1}^{m_O}
c_i^\top K_i^\top B e_k
\\
&=&
\sum_{i=1}^{m_O}
c_i^\top A_i e_k
\\
&=&
\sum_{i=1}^{m_O}\sum_{j=1}^{m_X}
c_{ij}
\left\langle
\mathcal K_O^\tau
\bigl(\gamma_i(*)\chi_j(\cdot)\bigr),
\chi_k
\right\rangle_{\rho_X}
\\
&=&
\left\langle
\mathcal K_O^\tau
\left(
\sum_{i=1}^{m_O}\sum_{j=1}^{m_X}
c_{ij}\gamma_i(*)\chi_j(\cdot)
\right),
\chi_k
\right\rangle_{\rho_X}
\\
&=&
\left\langle
\mathcal K_O^\tau f,
\chi_k
\right\rangle_{\rho_X},
\end{eqnarray*}
where $e_k$ denotes the $k$th standard basis vector in
$\mathbb R^{m_X}$. Hence,
\[
\left\langle
\mathcal K_O^\tau f-\widehat{\mathcal K}_O^\tau f,
\chi_k
\right\rangle_{\rho_X}
=0,
\qquad k=1,\ldots,m_X,
\]
showing that $\widehat{\mathcal K}_O^\tau f$ is the Galerkin
projection of $\mathcal K_O^\tau f$ onto
$\operatorname{span}(\chi_1,\ldots,\chi_{m_X})$.

\section{Implementation Details for Approximating $\mathcal K_O^\tau$}
\label{app:implementation}

The whitening procedure follows that used in the feature TCCA
algorithm proposed in \cite{Wu_Noé_JNS_2020}. For completeness, the procedure is
described below.
Given a sufficiently long trajectory
$\{(x_t,o_t)\}_{t=0}^{T}$, the dictionary functions $\chi$ are
whitened using the state samples
$\{x_t\}_{t=0}^{T-\tau}$ as follows:
\begin{enumerate}

\item The empirical mean of $\chi$ and its covariance matrix are
computed as
\[
\bar{\chi}
=
\frac{1}{T-\tau+1}
\sum_{t=0}^{T-\tau}\chi(x_t)
\]
and
\[
\mathrm{COV}_{\chi}
=
\frac{1}{T-\tau+1}
\sum_{t=0}^{T-\tau}
\chi(x_t)\chi(x_t)^\top
-
\bar{\chi}\bar{\chi}^\top,
\]
respectively.

\item A truncated eigendecomposition of the covariance matrix is
performed as
\[
\mathrm{COV}_{\chi}
\approx
Q S Q^\top,
\]
where $S$ is a diagonal matrix containing the eigenvalues larger than
a prescribed threshold $\epsilon_w$. In all numerical experiments, $\epsilon_w=10^{-10}$ is
used.

\item The dictionary functions $\chi$ are replaced by their whitened
counterparts according to
\[
\chi
:=
\begin{pmatrix}
\gptthree{\mathds 1}\\
S^{-1/2}Q^\top(\chi-\bar{\chi})
\end{pmatrix}.
\]

\end{enumerate}
The same whitening procedure is applied to $\gamma$ using the observable
samples $\{o_t\}_{t=\tau}^{T}$\gptthree{, with
$\gamma_1(o)\equiv 1$ as its first component}. After whitening, the resulting
dictionary functions satisfy the empirical orthonormality conditions
required in \eqref{eq:basis-constraint}.

The matrix representation of the finite-dimensional approximation of
$\mathcal K_O^\tau$ can then be estimated directly from the trajectory
data as
\[
K_i
=
\frac{1}{T-\tau+1}
\sum_{t=0}^{T-\tau}
\chi(x_t)
\gamma_i(o_{t+\tau})
\chi(x_{t+\tau})^\top,
\qquad
i=1,\ldots,m_O.
\]

\section{Relationship between \eqref{eq:functional-variational}
and \eqref{eq:residual}}\label{app:residual-equivalence}

\subsection{Equivalence under exact approximation of $\mathcal K_O^\tau$}\label{app:residual-exact-equivalence}

Under the ansatz $\xi=U^\top\chi$, the equivalence of the
constraints in \eqref{eq:functional-variational} and
\eqref{eq:residual} follows directly from
\eqref{eq:basis-constraint}. We now establish the equivalence of their objective functions
under the assumption that
$\hat{\mathcal K}_O^\tau=\mathcal K_O^\tau$, where $\hat{\mathcal K}_O^\tau$ denotes the finite-dimensional approximation
of $\mathcal K_O^\tau$ introduced in Section~\ref{sec:edmd}.

The functions $\{\xi_1,\ldots,\xi_m\}$ can be completed by
$\{\xi_{m+1},\ldots,\xi_{m_X}\}$ such that
$\{\xi_1,\ldots,\xi_{m_X}\}$ forms an orthonormal basis of
$\operatorname{span}\{\chi_1,\ldots,\chi_{m_X}\}$.
Therefore,
for each $i\in\{1,\ldots,m_O\}$ and $j\in\{1,\ldots,m\}$, we have
\begin{eqnarray*}
\mathcal K_O^\tau
\bigl(\gamma_i(*)\xi_j(\cdot)\bigr)
&=&
e_j^\top
\begin{pmatrix}
\mathcal K_O^\tau\bigl(\gamma_i(*)\xi_1(\cdot)\bigr)\\
\vdots\\
\mathcal K_O^\tau\bigl(\gamma_i(*)\xi_m(\cdot)\bigr)
\end{pmatrix}
\\
&=&
e_j^\top U^\top
\begin{pmatrix}
\mathcal K_O^\tau\bigl(\gamma_i(*)\chi_1(\cdot)\bigr)\\
\vdots\\
\mathcal K_O^\tau\bigl(\gamma_i(*)\chi_{m_X}(\cdot)\bigr)
\end{pmatrix}
\\
&=&
e_j^\top U^\top K_i^\top\chi,
\end{eqnarray*}
and
\begin{eqnarray*}
\mathcal U_\xi\mathcal K_O^\tau
\bigl(\gamma_i(*)\xi_j(\cdot)\bigr)
&=&
\mathcal U_\xi
\left(e_j^\top U^\top K_i^\top\chi\right)
\\
&=&
\sum_{k=1}^{m}
\left\langle
e_j^\top U^\top K_i^\top\chi,\xi_k
\right\rangle_{\rho_X}
\xi_k
\\
&=&
\sum_{k=1}^{m}
\left\langle
e_j^\top U^\top K_i^\top\chi,
e_k^\top U^\top\chi
\right\rangle_{\rho_X}
\left(e_k^\top U^\top\chi\right)
\\
&=&
e_j^\top U^\top K_i^\top U U^\top\chi,
\end{eqnarray*}
according to the orthonormality of the
dictionary functions $\chi$. Moreover, for $j>m$,
\[
\mathcal U_{O,\xi}
\bigl(\gamma_i(*)\xi_j(\cdot)\bigr)=0.
\]

It then follows that
\begin{eqnarray*}
\|\mathcal K_O^\tau\mathcal U_{O,\xi}-
\mathcal U_\xi\mathcal K_O^\tau\mathcal U_{O,\xi}\|_{\mathrm{HS}}^2
&=&
\sum_{i=1}^{m_O}\sum_{j=1}^{m_X}
\left\|
\left(\mathcal K_O^\tau-
\mathcal U_\xi\mathcal K_O^\tau\right)
\left(
\mathcal U_{O,\xi}
\bigl(\gamma_i(*)\xi_j(\cdot)\bigr)
\right)
\right\|_{\rho_X}^2
\\
&=&
\sum_{i=1}^{m_O}\sum_{j=1}^{m}
\left\|
\left(\mathcal K_O^\tau-
\mathcal U_\xi\mathcal K_O^\tau\right)
\bigl(\gamma_i(*)\xi_j(\cdot)\bigr)
\right\|_{\rho_X}^2
\\
&=&
\sum_{i=1}^{m_O}\sum_{j=1}^{m}
\left\|
e_j^\top U^\top K_i^\top
(I-UU^\top)\chi
\right\|_{\rho_X}^2
\\
&=&
\sum_{i=1}^{m_O}
\left\|
(I-UU^\top)K_iU
\right\|_{\mathrm {Frob}}^2,
\end{eqnarray*}
where $e_j$ is defined as in Appendix \ref{app:Galerkin}.

\subsection{Error bounds under inexact approximation}\label{app:residual-error-equivalence}

Based on the result of the previous subsection, we have
\begin{eqnarray*}
\|\mathcal{K}_{O}^{\tau}\mathcal{U}_{O,\xi}-\mathcal{U}_{\xi}\mathcal{K}_{O}^{\tau}\mathcal{U}_{O,\xi}\|_{\mathrm{HS}} & \le & \|\left(\mathcal{I}-\mathcal{U}_{\xi}\right)\hat{\mathcal{K}}_{O}^{\tau}\mathcal{U}_{O,\xi}\|_{\mathrm{HS}}\\
 &  & +\|\left(\mathcal{I}-\mathcal{U}_{\xi}\right)\left(\hat{\mathcal{K}}_{O}^{\tau}-\mathcal{K}_{O}^{\tau}\right)\mathcal{U}_{O,\xi}\|_{\mathrm{HS}}\\
 & \le & \sqrt{\sum_{i=1}^{m_{O}}\left\Vert (I-UU^{\top})K_{i}U\right\Vert _{\mathrm{Frob}}^{2}}\\
 &  & +\|\mathcal{I}-\mathcal{U}_{\xi}\|\cdot\|\hat{\mathcal{K}}_{O}^{\tau}-\mathcal{K}_{O}^{\tau}\|_{\mathrm{HS}}\cdot\|\mathcal{U}_{O,\xi}\|\\
 & = & \sqrt{\sum_{i=1}^{m_{O}}\left\Vert (I-UU^{\top})K_{i}U\right\Vert _{\mathrm{Frob}}^{2}}+\|\hat{\mathcal{K}}_{O}^{\tau}-\mathcal{K}_{O}^{\tau}\|_{\mathrm{HS}},
\end{eqnarray*}
and
\begin{eqnarray*}
\sqrt{\sum_{i=1}^{m_{O}}\left\Vert (I-UU^{\top})K_{i}U\right\Vert _{\mathrm{Frob}}^{2}} & = & \|\left(\mathcal{I}-\mathcal{U}_{\xi}\right)\hat{\mathcal{K}}_{O}^{\tau}\mathcal{U}_{O,\xi}\|_{\mathrm{HS}}\\
 & \le & \|\left(\mathcal{I}-\mathcal{U}_{\xi}\right)\mathcal{K}_{O}^{\tau}\mathcal{U}_{O,\xi}\|_{\mathrm{HS}}\\
 &  & +\|\left(\mathcal{I}-\mathcal{U}_{\xi}\right)\left(\hat{\mathcal{K}}_{O}^{\tau}-\mathcal{K}_{O}^{\tau}\right)\mathcal{U}_{O,\xi}\|_{\mathrm{HS}}\\
 & \le & \|\left(\mathcal{I}-\mathcal{U}_{\xi}\right)\mathcal{K}_{O}^{\tau}\mathcal{U}_{O,\xi}\|_{\mathrm{HS}}\\
 &  & +\|\hat{\mathcal{K}}_{O}^{\tau}-\mathcal{K}_{O}^{\tau}\|_{\mathrm{HS}},
\end{eqnarray*}
where $\mathcal I$ denotes the identity operator on $\mathcal L^2(\mathbb X,\rho_X)$.

These inequalities imply that the difference between the
square roots of the objective functions in
Eqs.~\eqref{eq:residual} and
\eqref{eq:functional-variational} is bounded above by
$\|\hat{\mathcal{K}}_{O}^{\tau}-\mathcal{K}_{O}^{\tau}\|_{\mathrm{HS}}$.

\section{Optimization of \eqref{eq:residual}}\label{app:optimization-algorithm}

\subsection{Reformulation of \eqref{eq:residual}}

Under the constraints in \eqref{eq:residual}, $U$ can be written as
\[
U=
\begin{pmatrix}
1 & \mathbf 0^\top\\
\mathbf 0 & V
\end{pmatrix},
\]
where $V\in\mathbb R^{(m_X-1)\times(m-1)}$ satisfies
$V^\top V=I$, and $\mathbf 0$ denotes a zero vector of appropriate
dimension. Accordingly, let
\[
K_i=
\begin{pmatrix}
K_{i,11} & K_{i,12}\\
K_{i,21} & K_{i,22}
\end{pmatrix},
\]
where $K_{i,21}\in\mathbb R^{m_X-1}$ and
$K_{i,22}\in\mathbb R^{(m_X-1)\times(m_X-1)}$. Then,
\begin{eqnarray*}
(I-UU^\top)K_iU
&=&
\begin{pmatrix}
0 & \mathbf 0^\top\\
\mathbf 0 & I-VV^\top
\end{pmatrix}
\begin{pmatrix}
K_{i,11} & K_{i,12}\\
K_{i,21} & K_{i,22}
\end{pmatrix}
\begin{pmatrix}
1 & \mathbf 0^\top\\
\mathbf 0 & V
\end{pmatrix}
\\
&=&
\begin{pmatrix}
0 & \mathbf 0^\top\\
(I-VV^\top)K_{i,21}
&
(I-VV^\top)K_{i,22}V
\end{pmatrix}.
\end{eqnarray*}
Defining the projection matrix $P=VV^\top$, we obtain
\begin{eqnarray*}
\left\|(I-UU^\top)K_iU\right\|_{\mathrm F}^2
&=&
\mathrm{tr}\left(
K_{i,21}K_{i,21}^\top(I-P)
\right)
\\
&&+
\mathrm{tr}\left(
K_{i,22}P K_{i,22}^\top(I-P)
\right)
\\
&=&
\mathrm{tr}\left[
\left(
K_{i,22}^\top K_{i,22}
-
K_{i,21}K_{i,21}^\top
\right)P
\right]
\\
&&-
\mathrm{tr}\left(
K_{i,22}P K_{i,22}^\top P
\right)
+
\|K_{i,21}\|^2.
\end{eqnarray*}

Thus, problem
\eqref{eq:residual} can be equivalently reformulated as
\begin{equation}\label{eq:optimization-P}
\min_{P\in\mathrm{Gr}(m-1,m_{X}-1)}L(P)=\sum_i\left[\mathrm{tr}\left(\left(K_{i,22}^{\top}K_{i,22}-K_{i,21}K_{i,21}^{\top}\right)P\right)-\mathrm{tr}\left(K_{i,22}PK_{i,22}^{\top}P\right)\right],
\end{equation}
where $\mathrm{Gr}(m-1,m_X-1)$ denotes the Grassmann manifold of
$(m-1)$-dimensional subspaces of $\mathbb R^{m_X-1}$.

\subsection{First-order Riemannian optimization of
\eqref{eq:optimization-P}}

The projection matrix $P$ is optimized iteratively according to
\begin{equation}\label{eq:iter-P}
P_{k+1}
=
\arg\min_{P\in\mathrm{Gr}(m-1,m_X-1)}
L_k(P),
\end{equation}
where
\[
L_k(P)
=
L(P_k)
+
\mathrm{tr}\left[
\nabla_P L(P_k)^\top(P-P_k)
\right]
+
\frac{1}{\eta_k}\|P-P_k\|_{\mathrm{Frob}}^2,
\]
and
\begin{equation}\label{eq:grad-L}
\nabla_P L(P)
=
\sum_i
\left(
K_{i,22}^\top K_{i,22}
-
K_{i,21}K_{i,21}^\top
-
K_{i,22}^\top P K_{i,22}
-
K_{i,22}P K_{i,22}^\top
\right).
\end{equation}
Here, $\eta_k$ is the step-size parameter at iteration $k$. For a sufficiently small $\eta_k$, minimizing $L_k(P)$ amounts to
optimizing a local first-order approximation of $L(P)$ around $P_k$.
Writing $P=VV^\top$ and $P_k=V_kV_k^\top$, with
$V^\top V=V_k^\top V_k=I$, gives
\begin{eqnarray*}
L_{k}(P) & = & \mathrm{tr}\left(\left(\nabla_{P}L(P_{k})\right)P\right)-\frac{2}{\eta_{k}}\mathrm{tr}\left(P^{\top}P_{k}\right)\\
 &  & +L(P_{k})-\mathrm{tr}\left(\left(\nabla_{P}L(P_{k})\right)P_{k}\right)\\
 &  & +\frac{1}{\eta_{k}}\mathrm{tr}\left(P^{\top}P\right)+\frac{1}{\eta_{k}}\mathrm{tr}\left(P_{k}^{\top}P_{k}\right)\\
 & = & \mathrm{tr}\left(V^{\top}\left(\nabla_{P}L(P_{k})-\frac{2}{\eta_{k}}P_{k}\right)V\right)\\
 &  & +L(P_{k})-\mathrm{tr}\left(\left(\nabla_{P}L(P_{k})\right)P_{k}\right)+2\eta_{k}^{-1}(m-1).
\end{eqnarray*}
Since only the first term on the r.h.s depends on $V$, and
$(\nabla_P L(P_k)-2\eta_k^{-1}P_k)$ is a  symmetric matrix, $L_k$ can be minimized
by taking $V=V_{k+1}$ as the orthonormal eigenvectors corresponding to
the $m-1$ smallest eigenvalues of
$(\nabla_P L(P_k)-2\eta_k^{-1}P_k)$. Accordingly, the solution to
\eqref{eq:iter-P} is given by
$P_{k+1}=V_{k+1}V_{k+1}^\top$.

\begin{lemma}\label{lem:stepsize}
If $\eta_k^{-1}\ge\sum_{i=1}^{m_O}\Vert K_{i,22}\Vert^2$, $L(P_{k+1})\le L(P_k)$ for $P_{k+1}$ given by \eqref{eq:iter-P}.
\end{lemma}
\begin{proof}
For any $P,P'\in\mathbb R^{(m_X-1)\times(m_X-1)}$,
\begin{eqnarray*}
\|\nabla_P L(P)-\nabla_P L(P')\|_{\mathrm{Frob}}
&=&
\left\|
\sum_i
\left[
K_{i,22}^\top(P-P')K_{i,22}
+
K_{i,22}(P-P')K_{i,22}^\top
\right]
\right\|_{\mathrm{Frob}}
\\
&\le&
2\sum_i
\|K_{i,22}\|^2
\|P-P'\|_{\mathrm{Frob}}.
\end{eqnarray*}
Thus, $\nabla_P L$ is Lipschitz continuous.
By the descent lemma,
\begin{eqnarray*}
L(P) & \le & L(P_{k})+\mathrm{tr}\left[\nabla_{P}L(P_{k})^{\top}(P-P_{k})\right]+\frac{L_{\nabla}}{2}\|P-P_{k}\|_{\mathrm{Frob}}^{2}\\
 & \le & L_{k}(P)
\end{eqnarray*}
for any $P$, if
\[
\eta_k^{-1}
\ge
\sum_i\|K_{i,22}\|^2.
\]

Since $L_k(P_k)=L(P_k)$, the update \eqref{eq:iter-P} guarantees
\[
L(P_{k+1})
\le
L_k(P_{k+1})
\le
L_k(P_k)
=
L(P_k).
\]
\end{proof}
This lemma shows that, for a sufficiently small step size
$\eta_k$, the iteration \eqref{eq:iter-P} guarantees that $L(P)$ is
non-increasing. Furthermore, any minimizer
$P^*\in\arg\min_{P\in\mathrm{Gr}(m-1,m_X-1)}L(P)$ is a fixed point of
the iteration. It is worth noting that the proposed optimization scheme is closely
related to the tangential Majorization-Minimization methods
commonly used in Riemannian optimization \cite{li2024convergence}. The main difference is that,
owing to the specific structure of our problem, our scheme minimizes $L_k$ directly over the manifold at each iteration, without performing a
local search in the tangent space followed by a retraction onto the
manifold.

\subsection{Step-size adaptation and algorithm description}

The step-size parameter given in Lemma~\ref{lem:stepsize} may be overly
conservative and lead to slow convergence. In practice, the suitability
of $\eta_k$ is assessed using the Armijo condition \cite{Armijo1966}, which
requires
\begin{equation}\label{eq:armijo}
L(P_{k+1})
\le
L(P_k)
+
c_\eta
\mathrm{tr}\left[
\nabla_P L(P_k)^\top(P_{k+1}-P_k)
\right],
\end{equation}
where $c_\eta\in(0,1)$ is a step-size control parameter. If this
condition is satisfied, $P_{k+1}$ is accepted. Otherwise, $\eta_k$ is
reduced and $P_{k+1}$ is recomputed.

The complete optimization procedure is summarized in
Algorithm~\ref{alg:psi}.

\begin{algorithm}[t]
\caption{First-order Riemannian optimization with adaptive step-size}
\label{alg:psi}
\begin{algorithmic}[1]

\Require Initial projection matrix $P_0\in\mathrm{Gr}(m-1,m_X-1)$, initial step size
$\eta_0>0$, maximum number of iterations $k_{\max}$, 
backtracking parameter $\beta\in(0,1)$, step-size enlargement factor
$\gamma\geq 1$, maximum step size $\eta_{\max}$, step-size control parameter $c_\eta >0$, and tolerance
$\epsilon>0$

\For{$k=0,\ldots,k_{\max}-1$}
    \State Calculate $\nabla_PL(P_k)$ by \eqref{eq:grad-L}
    \Loop
        \State Solve the eigenvalue problem:
        \[
        (\nabla_P L(P_k)-2\eta_k^{-1}P_k)v_i=\lambda_iv_i,\quad i=1,\ldots,m_X-1
        \]
        ~~~~~~~~~where $\lambda_1\le\ldots\le\lambda_{m_X-1}$ and $\Vert v_i\Vert=1$
        \State Let $V_{k+1}:=(v_1,\ldots,v_{m-1})\in\mathbb R^{(m_X-1)\times(m-1)}$
        \State Let $P_{k+1}:=V_{k+1}V_{k+1}^\top$
        \If{\eqref{eq:armijo} holds}
            \State \textbf{break}
        \EndIf

        \State Let
        $\eta_k:=\beta\eta_k$
    \EndLoop

    \State Calculate $\eta_{k+1}=\min\{\gamma\eta_k,\eta_{\max}\}$

    \If{$\|P_{k+1}-P_k\|_{\mathrm{Frob}}<\epsilon$}
        \State \textbf{break}
    \EndIf

\EndFor

\State \Return $
U=
\begin{pmatrix}
1 & \mathbf 0^\top\\
\mathbf 0 & V_{k+1}
\end{pmatrix}
$

\end{algorithmic}
\end{algorithm}

\subsection{Heuristic initialization}

In this work, we adopt a heuristic strategy to initialize $P$ based on
a simplified form of the loss function $L(P)$ in
\eqref{eq:optimization-P}. Specifically, by omitting the quadratic
term in $P$, the resulting optimization problem contains only the
linear term and can be solved directly. Let $V$ consist of the
orthonormal eigenvectors corresponding to the $m-1$ smallest
eigenvalues of
\[
\sum_i
\left(
K_{i,22}^\top K_{i,22}
-
K_{i,21}K_{i,21}^\top
\right).
\]
Then, $P=VV^\top$ minimizes the resulting linear term. Our numerical
experience suggests that using a point near this solution for
initialization generally improves optimization efficiency.

In our experiments, we first construct $V_0$ in this manner and then
add independent Gaussian noise with standard deviation $0.1$ to each
of its entries. A QR decomposition is subsequently applied to restore
orthonormality, and the initial projection matrix is set to
$P_0=V_0V_0^\top$. Algorithm~\ref{alg:psi} is run multiple times with
independently perturbed initializations, and the solution attaining
the smallest value of $L(P)$ is selected as the final result.

\section{Proof of \eqref{eq:observable-distance}}
\label{app:proof-observable-distance}

Suppose that the approximation of $\mathcal K_O^\tau$ introduced in
Section~\ref{sec:edmd} is exact and that \eqref{eq:residual} is solved
exactly with a zero objective value. Then,
$\mathcal U_\xi\mathcal K_O^\tau\mathcal U_{O,\xi}
=\mathcal K_O^\tau\mathcal U_{O,\xi}$. Therefore, for each $i$ and $j$,
\begin{eqnarray*}
\mathcal K_O^\tau(\gamma_i(*)\xi_j(\cdot))
&=&
\mathcal K_O^\tau\mathcal U_{O,\xi}
(\gamma_i(*)\xi_j(\cdot))
\\
&=&
\mathcal U_\xi\mathcal K_O^\tau\mathcal U_{O,\xi}
(\gamma_i(*)\xi_j(\cdot))
\\
&=&
\mathcal U_\xi
\left(e_j^\top U^\top K_i^\top\chi\right)
\\
&=&
\sum_k
\left\langle
e_j^\top U^\top K_i^\top\chi,\xi_k
\right\rangle_{\rho_X}\xi_k
\\
&=&
\sum_k
\left\langle
e_j^\top U^\top K_i^\top\chi,\chi^\top Ue_k
\right\rangle_{\rho_X}
e_k^\top\xi
\\
&=&
e_j^\top U^\top K_i^\top U\xi,
\end{eqnarray*}
where the last equality follows from the orthonormality of the
dictionary functions $\chi$.

It follows that
\begin{eqnarray*}
&&
\sum_{i,j}
\left(
\mathcal K_O^\tau(\gamma_i(*)\xi_j(\cdot))(x)
-
\mathcal K_O^\tau(\gamma_i(*)\xi_j(\cdot))(x')
\right)^2
\\
&=&
\sum_{i,j}
\left[
e_j^\top U^\top K_i^\top U
\left(\xi(x)-\xi(x')\right)
\right]^2
\\
&=&
\left(\xi(x)-\xi(x')\right)^\top
\left(
\sum_i U^\top K_iUU^\top K_i^\top U
\right)
\left(\xi(x)-\xi(x')\right)
\\
&=&
\left(\xi_{2:m}(x)-\xi_{2:m}(x')\right)^\top
\tilde U^\top
\left(
\sum_i K_iUU^\top K_i^\top
\right)
\tilde U
\left(\xi_{2:m}(x)-\xi_{2:m}(x')\right)
\\
&=&
\left(\xi_{2:m}(x)-\xi_{2:m}(x')\right)^\top
R\Sigma R^\top
\left(\xi_{2:m}(x)-\xi_{2:m}(x')\right)
\\
&=&
\sum_{k=2}^{m}
\sigma_k
\left(
\tilde\xi_k(x)-\tilde\xi_k(x')
\right)^2
\end{eqnarray*}
with $\xi_{2:m}=(\xi_2,\ldots,\xi_m)^\top$,
which proves \eqref{eq:observable-distance}.

\section{Predictive interpretation of VAMP representations}
\label{app:vamp-prediction}

For the Koopman operator $\mathcal K^\tau$, the rank-$m$
approximation obtained by VAMP can be expressed as
\begin{eqnarray*}
\mathcal K^\tau f(x)
&=&
\mathbb E\left[f(X_{t+\tau})\mid X_t=x\right]\\
&\approx&
\sum_{i=1}^{m}
s_i\left\langle f,\zeta_i\right\rangle_{\rho_Y}
\xi_i(x)
\end{eqnarray*}
for any $f\in\mathcal L^2(\mathbb X,\rho_Y)$,
where $s_i$, $\xi_i$, and $\zeta_i$ are approximations
of the $i$-th singular value, left singular function,
and right singular function of $\mathcal K^\tau$,
respectively, with $s_1=1$ and
$\xi_1=\zeta_1=\gptthree{\mathds 1}$. In addition, under the data collection setting described in Appendix \ref{app:distribution},
$\rho_Y$ denotes the average of the marginal
distributions of $\{X_{t}^{s}|t\in[\tau,T],s\in[1,S]\}$.

The above approximation implies that the conditional
expectation of any square-integrable function of the future
state can be approximately expressed as a linear combination
of the dominant left singular functions $\xi=(\xi_1,\ldots,\xi_m)^\top$ evaluated at the
current state. By repeatedly applying the finite-rank
approximation of $\mathcal K^\tau$, conditional expectations
at longer prediction horizons can also be approximated
as linear combinations of these functions.
Thus, the representation
$\xi(X_t)$
can be regarded as an approximately sufficient statistic
of the current state for predicting future state distributions.

\section{Experimental Details}\label{app:experimental-details}

\subsection{Data preprocessing}

Except for the discrete state $X_t$ in Section~\ref{sec:HMM}, all
continuous state variables and observables used in the experiments are
standardized before model construction. Specifically, each dimension
is independently transformed to have zero mean and unit variance.

\subsection{Construction of $\gamma$ and $\chi$}\label{app:dictionary}

In all experiments, the observable dictionary $\gamma$ before the whitening
transformation is constructed using shallow neural networks with
randomly generated parameters \cite{tabish2025deep}. Specifically, the dictionary functions
are given by
\[
\gamma_i(o)
=
\exp\left[
-\frac{1}{2}
\left(\theta_i^\top o+\varphi_i\right)^2
\right],
\]
where each entry of $\theta_i$ is independently sampled from the
uniform distribution on $(-1,1)$, and $\varphi_i$ is independently
sampled from the uniform distribution on $(0,1)$. The dimension of
$\gamma$ is set to $60$.

For the state process in Section~\ref{sec:diffusion-1} and Section~\ref{sec:diffusion-2}, the state
dictionary $\chi$ before the whitening transformation is constructed
in the same manner with dimensions $60$ and $120$, respectively. For the state process in
Section~\ref{sec:HMM}, $\chi(X_t)$ is a $9$-dimensional one-hot vector
indicating which of the nine possible joint states $X_t=(Y_t,Z_t)$
occupies.

\subsection{Hyperparameters of Algorithm~\ref{alg:psi}}

For all experiments, the hyperparameters of Algorithm~\ref{alg:psi}
are set to
\[
\eta_0=1,\qquad
\epsilon=10^{-8},\qquad
\eta_{\max}=10^6,\qquad
k_{\max}=200,
\]
\[
\beta=0.5,\qquad
\gamma=2,\qquad
c_\eta=10^{-4}.
\]
Unless otherwise stated, the optimization is repeated 20 times with independent initializations, and the solution attaining
the smallest value of $L(P)$ is selected as the final result.

\subsection{Implementation of VAMP}
\label{app:vamp-implementation}

In all examples, VAMP is fitted separately on each training
trajectory using the same trajectory data, state dictionary $\chi$,
and training lag $\tau$ as ODMD,
and we use the \texttt{deeptime.decomposition.VAMP} class in the \texttt{deeptime} package
\cite{hoffmann2022deeptime}.
The VAMP representation consists of the constant function and the
leading nontrivial left singular functions, yielding the same
representation dimension $m=3$ as ODMD.

\subsection{Simulation of $(Y_t,Z_t)$ in
Section~\ref{sec:diffusion-1} and Section~\ref{sec:diffusion-2}}\label{app:simulation}

The state process
$X_t=(Y_{t,1},Y_{t,2},Z_{t,1},Z_{t,2})$ consists of two independent
two-dimensional diffusion processes
$Y_t=(Y_{t,1},Y_{t,2})$ and $Z_t=(Z_{t,1},Z_{t,2})$, governed by
\begin{align*}
dY_t
&=
-\nabla V_{\mathrm{double\ well}}(Y_t)\,dt
+2\,dW_t^Y,
\\
dZ_t
&=
-\nabla V_{\mathrm{Mueller}}(Z_t)\,dt
+\sqrt{10}\,dW_t^Z,
\end{align*}
where $W_t^Y$ and $W_t^Z$ are independent two-dimensional Wiener
processes. The potential functions are
\begin{align*}
V_{\mathrm{double\ well}}(x_1,x_2)
&=
10(x_1^2-1)^2
+
20(x_1^2+x_2-1)^2,
\\
V_{\mathrm{Mueller}}(x_1,x_2)
&=
\sum_{i=1}^4
A_i
\exp\left[
a_i(x_1-\bar{x}_i)^2
+b_i(x_1-\bar{x}_i)(x_2-\bar{y}_i)
+c_i(x_2-\bar{y}_i)^2
\right],
\end{align*}
with
\[
(A_1,\ldots,A_4)
=
\left(
-\frac{100}{3},
-\frac{50}{3},
-\frac{85}{3},
\frac{5}{2}
\right),
\]
\[
(a_1,\ldots,a_4)=(-1,-1,-6.5,0.7),
\qquad
(b_1,\ldots,b_4)=(0,0,11,0.6),
\]
\[
(c_1,\ldots,c_4)=(-10,-10,-6.5,0.7),
\]
and
\[
(\bar{x}_1,\ldots,\bar{x}_4)=(1,0,-0.5,-1),
\qquad
(\bar{y}_1,\ldots,\bar{y}_4)=(0,0.5,1.5,1).
\]
Both diffusion processes are simulated using the Euler--Maruyama
scheme with a step size of $10^{-4}\,\mathrm s$. The trajectories are recorded
every $50$ simulation steps, resulting in a time interval of
$5\times10^{-3}\,\mathrm s$ between consecutive frames. Each trajectory contains
$7.5\times10^4$ frames. The lag time used for constructing ODMD is
$\tau=2.5\times10^{-2}\,\mathrm s$, corresponding to five consecutive frame intervals.

\subsection{Calculation of implied timescales}\label{app:its}

In Section~\ref{sec:HMM}, the implied timescales of $\{Y_t\}$ and
$\{Z_t\}$ are calculated directly from the eigenvalues of their
respective transition matrices $P_Y$ and $P_Z$.
Specifically, for an eigenvalue $\lambda_i$, the corresponding
implied timescale is given by
\[
t_i=-\frac{1}{\log|\lambda_i|}.
\]

\begin{figure}[t]
    \centering
    \includegraphics[width=0.9\linewidth]{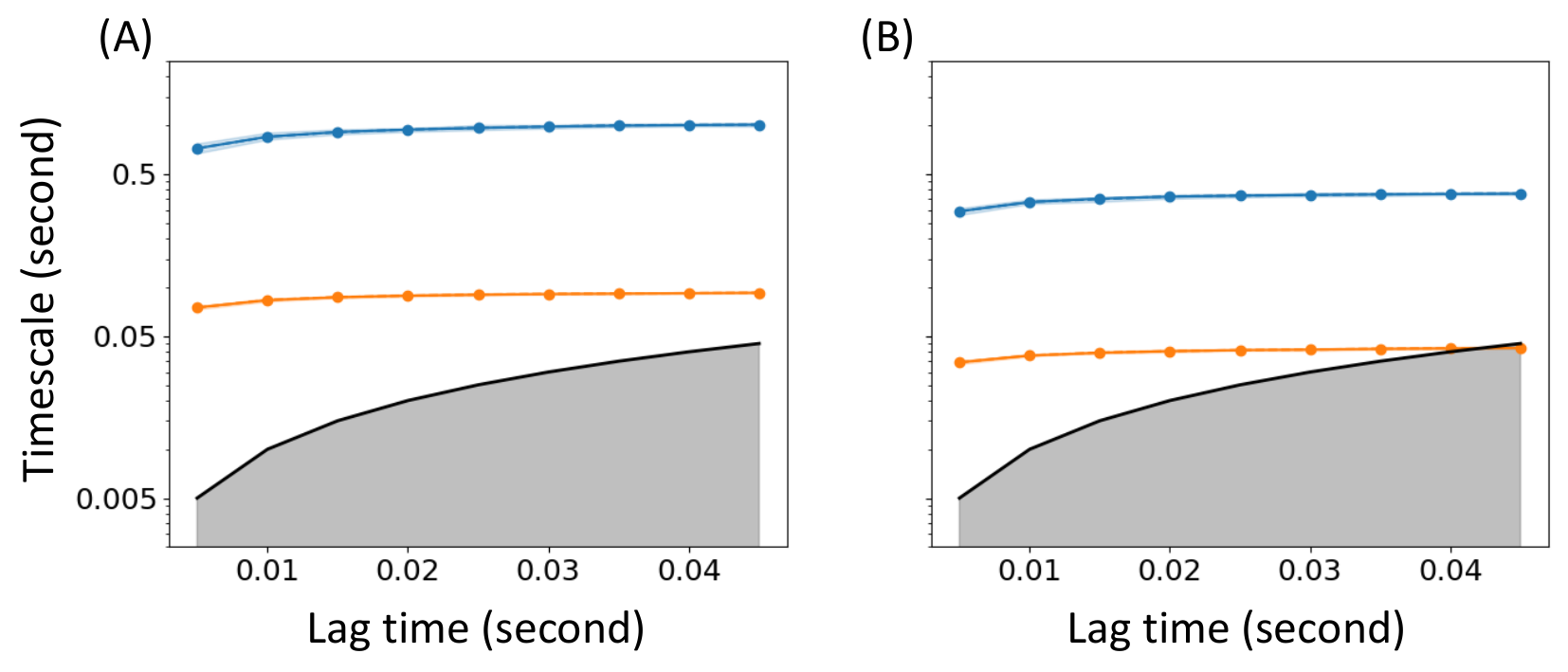}
    \caption{
    The two largest nontrivial implied timescales of (A) $Y_t$ and
    (B) $Z_t$. The trajectories are discretized into $50$ states using
    $k$-means clustering, and the implied timescales are estimated using
    Bayesian Markov state models implemented in deeptime. Error bars
    indicate the uncertainty estimated from posterior samples of the
    Bayesian Markov state models. The shaded region indicates timescales
    shorter than the lag time.
    }
    \label{fig:diffusion-its}
\end{figure}

In Section~\ref{sec:diffusion-1}, the two largest nontrivial implied
timescales of $\{Y_t\}$ and $\{Z_t\}$ are estimated using Markov state
models and reported in Fig.~\ref{fig:diffusion-its}.
To facilitate comparison with the reduced dynamics learned by ODMD
in Sections~\ref{sec:diffusion-1} and \ref{sec:diffusion-2},
we calculate the implied timescales from the eigenvalues of
$\widehat{G^k}$ at the same selected lag times $k\tau$.
For an eigenvalue $\lambda_i^{(k)}$ of $\widehat{G^k}$,
the corresponding implied timescale is given by
\[
t_i(k\tau)=-\frac{k\tau}{\log|\lambda_i^{(k)}|}.
\]

\subsection{Nonlinear observation map for the diffusion process}\label{app:nonlinear-obs}

For the experiment in Section~\ref{sec:diffusion-2}, let
\[
S_t
=
\begin{pmatrix}
Y_t\\
Z_t
\end{pmatrix}
=
\begin{pmatrix}
Y_{t,1}\\
Y_{t,2}\\
Z_{t,1}\\
Z_{t,2}
\end{pmatrix}
\in \mathbb{R}^4
\]
denote the latent state composed of the double-well and M\"uller processes.
Before applying the nonlinear observation map, each component of $S_t$ is
standardized using the training trajectory. Define
\[
\mu
=
\frac{1}{N}
\sum_{n=1}^{N} S_n
\]
and
\[
d_j^2
=
\frac{1}{N}
\sum_{n=1}^{N}
(S_{n,j}-\mu_j)^2,
\qquad j=1,\ldots,4.
\]
Let
\[
D
=
\operatorname{diag}
(d_1,\ldots,d_4).
\]
The standardized latent state is then
\[
\widetilde S_t
=
D^{-1}(S_t-\mu).
\]
We use the same training estimates of $\mu$ and $D$ in all subsequent
evaluations, including the estimation of $R_Y^2$ and $R_Z^2$.

We next apply a fixed orthogonal mixing matrix
\[
Q
=
\frac{1}{2}
\begin{pmatrix}
1 & 1  & 1  & 1\\
1 & -1 & 1  & -1\\
1 & 1  & -1 & -1\\
1 & -1 & -1 & 1
\end{pmatrix},
\]
which satisfies
\[
Q^\top Q = QQ^\top = I.
\]
The mixed latent variables are transformed according to
\[
u_t
=
\tanh\left(
\frac{1}{2}
Q\widetilde S_t
\right),
\]
where $\tanh$ acts componentwise. The remaining construction of the
nonlinear observation map follows Section~\ref{sec:diffusion-2}

\subsection{Estimation of the fraction of variance explained}\label{app:estimation_subsystem_dependence}
We estimate the fractions of variance in the learned coordinates
explained by $Y_t$ and $Z_t$, denoted by $R_Y^2$ and $R_Z^2$ in
\eqref{eq:subsystem-dependence}, for the experiments in Sections~\ref{sec:diffusion-1} and ~\ref{sec:diffusion-2}. We keep the
learned ODMD mapping $\xi$ fixed throughout the evaluation. Since the
two subsystems are independent, we estimate the conditional mean
given one subsystem by holding its state fixed and averaging over
samples from the other.

We first describe the estimation of $R_Z^2$. We independently sample
$N_{\mathrm{fixed}}$ states
\[
z^{(1)},\ldots,z^{(N_{\mathrm{fixed}})}
\]
from the trajectory of the M\"uller process and
$N_{\mathrm{nuis}}$ states
\[
y^{(1)},\ldots,y^{(N_{\mathrm{nuis}})}
\]
from the trajectory of the double-well process. For each pair $(a,b)$,
we construct the latent state
\[
S^{(a,b)}
=
\begin{pmatrix}
y^{(b)}\\
z^{(a)}
\end{pmatrix},
\]
The corresponding input state is
\[
X^{(a,b)}
=
\begin{cases}
S^{(a,b)}, & \text{in Section~\ref{sec:diffusion-1}},\\
F(S^{(a,b)}), & \text{in Section~\ref{sec:diffusion-2}}.
\end{cases}
\]
For the nonlinear-observation experiment, all parameters of $F$
are fixed at their training values. In both experiments,
the preprocessing used during training is also applied
when evaluating the learned representation.

The learned representation is then evaluated as
\[
\xi^{(a,b)}
=
\xi\!\left(X^{(a,b)}\right).
\]
For each fixed M\"uller state $z^{(a)}$, the conditional mean is
approximated by
\[
\widehat m_Z(z^{(a)})
=
\frac{1}{N_{\mathrm{nuis}}}
\sum_{b=1}^{N_{\mathrm{nuis}}}
\xi^{(a,b)}.
\]
The global mean over all constructed samples is
\[
\overline{\xi}
=
\frac{1}{
N_{\mathrm{fixed}}N_{\mathrm{nuis}}
}
\sum_{a=1}^{N_{\mathrm{fixed}}}
\sum_{b=1}^{N_{\mathrm{nuis}}}
\xi^{(a,b)}.
\]
We estimate $R_Z^2$ as
\[
\widehat{R_Z^2}
= 1 -
\frac{
  \displaystyle
  \sum_{a=1}^{N_{\mathrm{fixed}}}
  \sum_{b=1}^{N_{\mathrm{nuis}}}
  \left\|
    \xi^{(a,b)}-\widehat{m}_Z(z^{(a)})
  \right\|^2
}{
  \displaystyle
  \sum_{a=1}^{N_{\mathrm{fixed}}}
  \sum_{b=1}^{N_{\mathrm{nuis}}}
  \left\|
    \xi^{(a,b)}-\bar{\xi}
  \right\|^2
}.
\]
The numerator measures the variation remaining when $Z_t$ is held
fixed, and the denominator measures the total variation in the
learned coordinates. Thus, $\widehat{R_Z^2}$ is the fraction of this
total variation explained by differences across the sampled
M\"uller states.

We estimate $R_Y^2$ analogously by fixing each double-well state
and averaging over sampled M\"uller states. Both estimates include
all learned coordinates. The constant coordinate $\xi_1=\gptthree{\mathds 1}$
contributes zero to both sums.

We use $N_{\mathrm{fixed}}=2000$ and $N_{\mathrm{nuis}}=64$,
reusing the same 64 nuisance samples for every fixed state
within each estimate.

Let $\lambda_j(k\tau)$ denote a nontrivial eigenvalue of $\widehat {G^k}$.
The corresponding implied timescale is computed as
\[
t_j(k\tau)
=
-\frac{k\tau}{
\log |\lambda_j(k\tau)|
}.
\]
We evaluate the reduced dynamics at lag times
\[
k\tau
\in
\{0.025,0.05,0.075,0.1,0.15, 0.2, 0.25\}.
\]

For comparison, reference dynamical models are constructed directly from the latent M\"uller and double-well trajectories using the same way in Appendix~\ref{app:its}.

\subsection{Evaluation of future observable predictions}
\label{app:qoi-prediction-experiments}

The classes for the observable were obtained by $k$-means clustering of the
pooled measurements of the observable from the ten training trajectories,
with five classes in Section~\ref{sec:HMM} and 20 classes shared
by Sections~\ref{sec:diffusion-1} and~\ref{sec:diffusion-2}.
For each trajectory and prediction horizon, we fitted linear
predictors by least squares using the fixed ODMD representation,
the fixed VAMP representation, and the full state dictionary
$\chi$, respectively. \gptthree{The RPE in
\eqref{eq:relative-prediction-error} uses the same valid pairs to fit
the readouts and evaluate their errors. It measures the in-sample
change in prediction loss when the readout uses the reduced
representation in place of the full state dictionary.}

For the state-conditioned RPEs, the 50 regions were obtained
by $k$-means clustering of the pooled $Z_t$ coordinates from
the ten training trajectories, and the results are shown for
the first run.

To draw the metastable-state boundaries, we partitioned the
M\"uller coordinate space into 50 microstates by $k$-means
clustering of a 150,000-frame reference trajectory.
A reversible MSM was fitted using the transition counts
pooled from the ten training trajectories at a lag time of
$0.05\,\mathrm{s}$.
We then identified three metastable states using the PCCA+
implementation (\texttt{deeptime.markov.pcca}) in
deeptime \cite{hoffmann2022deeptime}, assigning each microstate
to the metastable state with the highest membership.

\subsection{Sensitivity to the reduced dimension}
\label{app:dimension_sensitivity}

\begin{figure}[tbp]
    \centering
    \includegraphics[width=0.96\linewidth]{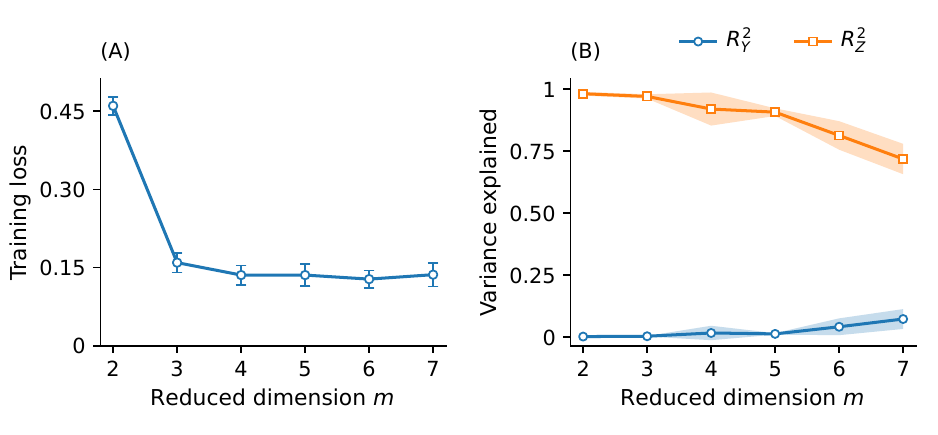}
    \caption{Sensitivity of ODMD to the reduced dimension $m$.
    (A) Training loss as a function of $m$.
    (B) Fractions of the total variance in the learned
    representation $\xi(X_t)$ explained by $Y_t$ alone
    and $Z_t$ alone, denoted by $R_Y^2$ and $R_Z^2$,
    respectively.
    Error bars and shaded bands indicate standard deviations
    over 10 independent experiments.}
    \label{fig:diffusion-dimension-sensitivity}
\end{figure}

To examine the effect of the reduced dimension $m$, we train
ODMD separately for $m=2,\ldots,7$, keeping the training data,
the state and observable dictionaries, the training lag
$\tau=0.025\,\mathrm{s}$, and the estimated matrices $K_i$ fixed.
As shown in Fig.~\ref{fig:diffusion-dimension-sensitivity}(A),
the training loss decreases sharply from $m=2$ to $m=3$
and changes only slightly thereafter.
This suggests a practical strategy for selecting $m$:
one can examine the training loss as a function of $m$
and identify the elbow beyond which increasing the reduced
dimension yields little further reduction in the loss.
In this example, the elbow at $m=3$ supports the choice
made in the main text.

Fig.~\ref{fig:diffusion-dimension-sensitivity}(B) shows how
the dependence of the learned representation on the two
subsystems varies with $m$.
Although $R_Z^2$ gradually decreases and $R_Y^2$ increases
as $m$ increases, $R_Z^2$ remains substantially larger
than $R_Y^2$ across all tested dimensions.
Even at $m=7$, the observable-relevant M\"uller process $Z_t$
alone explains more than 70\% of the total variance in
$\xi(X_t)$, whereas the observable-irrelevant double-well process
$Y_t$ alone explains less than 10\%.
Thus, even when additional dimensions are introduced,
ODMD still preferentially captures information from the
observable-relevant subsystem.

\end{appendices}

\end{document}